\documentclass[11pt]{amsart}
\usepackage{amsmath,amssymb}
\usepackage{tikz}
\numberwithin{equation}{section}
\newtheorem{theorem}{Theorem}[section]
\newtheorem{lemma}[theorem]{Lemma}
\newtheorem{proposition}[theorem]{Proposition}
\newtheorem{conjecture}{Conjecture}

\theoremstyle{remark}
\newtheorem{remark}[theorem]{Remark}
\DeclareMathOperator{\sech}{sech}
\DeclareMathOperator{\arcosh}{arcosh}
\title[Minimal spheres of unbounded index]{A residual counterexample to the Finite Genus Finite Index Conjecture on \(\mathbb{RP}^3\)}

\author[H.~Qiu]{Hongbing Qiu}
\address{School of Mathematics and Statistics, Wuhan University, Wuhan
430072, P. R. China}
\email{hbqiu@whu.edu.cn}
\author[J.~Yin]{Jiabin Yin}
\address{School of Mathematics and Statistics, Xinyang Normal University, Xinyang
464000, P. R. China}
\email{jiabinyin@126.com}
\date{}


\begin{document}
\begin{abstract}
We construct a nonempty open set \(\mathcal U\) of smooth metrics
on \(\mathbb{RP}^3\) with positive scalar curvature and without
stable embedded minimal two-spheres. For every metric in
\(\mathcal U\), the universal cover \(\mathbb S^3\) contains
antipodally invariant embedded minimal two-spheres of arbitrarily
large Morse index. Moreover, the lifted metric is bumpy for every
metric in a residual subset of \(\mathcal U\). This disproves the
sufficiency direction of Meeks's Finite Genus Finite Index
Conjecture in its residual formulation, already in genus zero.
\end{abstract}
\maketitle

\section{Introduction}

The genus and the Morse index of a closed embedded minimal surface
describe its topology and its instability as a critical point of
area. In the Simon--Smith min-max
construction, the topology of a sweepout bounds the genus of the
surfaces it produces \cite{Ketover}. For generic metrics, Marques
and Neves related the index of multiplicity-one Almgren--Pitts min-max
hypersurfaces to the dimension of the parameter class \cite{MarquesNeves}.
Together with area bounds, index bounds also give smooth subsequential
convergence with possible multiplicity away from finitely many points
\cite{Sharp}. It is therefore natural to ask whether the topology of
the surface alone can control its index in a fixed ambient metric.

Pitts and Rubinstein raised this question in connection with
spherical space forms \cite{PittsRubinstein,HNR}. We write
\((\widetilde M,\widetilde g)\) for the universal cover of
\((M,g)\) with the lifted metric. Meeks recorded the following
existence assertion \cite[Conjecture~3.25, p.~467]{Meeks}. Both
conjectures below are stated in paraphrased form.

\begin{conjecture}\label{conj:pr}
Let \(M\) be a closed three-manifold with finite fundamental group.
There exists a Riemannian metric \(g\) on \(M\), generic in the sense
that closed embedded minimal surfaces carry no nonzero Jacobi fields,
such that, for every fixed genus, the closed embedded minimal surfaces
of that genus in \((\widetilde M,\widetilde g)\) have uniformly bounded
Morse index.
\end{conjecture}

For a given generic metric, Meeks proposed the following criterion
\cite[Conjecture~3.26, p.~468]{Meeks}.

\begin{conjecture}\label{conj:meeks}
Let \(M\) be a closed three-manifold. For a generic Riemannian metric
\(g\) on \(M\), the following conditions are equivalent.
\begin{enumerate}
\item The manifold \((M,g)\) contains no stable embedded minimal
two-sphere.
\item For every fixed genus, the closed embedded minimal surfaces
of that genus in \((\widetilde M,\widetilde g)\) have uniformly
bounded Morse index.
\end{enumerate}
\end{conjecture}

Meeks explains genericity in terms of the absence of nonzero Jacobi
fields on closed embedded minimal surfaces \cite[p.~467]{Meeks}. We
interpret genericity as bumpiness of the lifted metric in White's
sense \cite[Theorem~2.1]{White}, so that every closed immersed minimal
submanifold of the cover has trivial Jacobi kernel. By
Lemma~\ref{lem:white}, this is equivalent to bumpiness of the metric on
the base. In Conjecture~\ref{conj:meeks}, the phrase ``for a generic
metric'' can be read either in this sense or as ``for all metrics in a
residual set''; Theorem~\ref{thm:main} applies under both readings.

The first-eigenvalue estimate of Choi and Wang and the
eigenvalue--area inequality of Yang and Yau give fixed-genus
area bounds in positive Ricci curvature \cite{ChoiWang,YangYau}.
Choi and Schoen proved smooth compactness at fixed genus in
this setting \cite{ChoiSchoen}.

We now deduce the existence assertion in
Conjecture~\ref{conj:pr}. By Perelman's elliptization theorem,
a closed three-manifold with finite fundamental group carries
a spherical space form metric \cite[Corollary~0.2(b)]{MorganTian}.
The nonempty open set of positive Ricci metrics therefore contains
a metric with bumpy lift by White's theorem and Lemma~\ref{lem:white}.
On its universal cover, any fixed-genus sequence with index tending
to infinity would have a smooth subsequential limit by Choi and
Schoen's theorem. The Jacobi eigenvalues converge by the min--max
principle, and the limiting operator has no zero eigenvalue.
The indices are thus eventually equal to the index of the limit,
a contradiction.

For the fixed-metric question in Conjecture~\ref{conj:meeks},
Hass, Norbury, and Rubinstein \cite[Theorem~1]{HNR} constructed
metrics with embedded minimal two-spheres of arbitrarily large
index on every closed three-manifold. Colding and
Hingston \cite[Theorem~0.2]{ColdingHingston} constructed metrics
with embedded minimal tori of arbitrarily large index. They also discussed
whether such bounds should hold for a generic metric, and why bumpiness
does not seem to be the right notion of genericity. For each
prescribed genus, Colding and De Lellis \cite{CDL} obtained examples of unbounded
index, including metrics of positive scalar curvature on spherical
space forms. The local
structure theorems of Colding and Minicozzi describe how embedded
minimal surfaces of fixed genus can develop small necks and how
they behave in regions without small necks \cite{CMFixed}.

A connected closed two-sided stable minimal surface
in an oriented three-manifold of positive scalar curvature is a
two-sphere \cite[Theorem~3]{FischerColbrieSchoen}.
Chodosh, Ketover, and Maximo proved that a uniform index bound
in a fixed closed three-manifold of positive scalar curvature gives
uniform area and genus bounds for connected closed embedded minimal
surfaces \cite[Theorem~1.3]{CKM}. Under bumpiness in White's
immersed sense, the index bound also gives finiteness
\cite[Corollary~1.8]{CKM}. Carlotto \cite{Carlotto} obtained a
related finiteness result for metrics with nondegeneracy of the
embedded surfaces, under the additional assumption that there is
no embedded minimal projective plane. He also proved finiteness
under the stronger bumpiness condition. In a general closed
three-manifold, Ejiri and Micallef bound the index of a closed
orientable minimal surface in terms of its area and genus
\cite[Theorem~4.3]{EjiriMicallef}. For closed embedded minimal
surfaces, Caniato bounds the first mod-two Betti number by a
constant times the sum of area and index \cite{Caniato26}.
The estimate of Ejiri and Micallef implies that a sequence of
orientable surfaces of fixed genus with index tending to infinity
also has area tending to infinity.

For generic metrics, Song and Zhou \cite[Theorem~0.1]{SZ} showed
that a closed connected embedded two-sided stable minimal
hypersurface can be approached, in the sense of normalized varifolds, by
embedded minimal hypersurfaces with area and index tending to
infinity. Tongrui Wang \cite[Theorems~1.4 and~1.5]{TWang26}
proved equivariant multiplicity-one and infinitude results in
prescribed homology classes under his orbit and local
\(G\)-boundary-type hypotheses. His infinitude theorem assumes
that the metric is \(G\)-bumpy, and Remark~1.6 gives the positive
Ricci curvature case. In these works the genus is not prescribed.
In genus zero, Wang and Zhou proved the existence of
at least four distinct embedded minimal two-spheres in \(\mathbb S^3\)
for bumpy metrics and for metrics of positive Ricci curvature
\cite{WZFour}, and of
at least two such spheres for arbitrary metrics
\cite[Theorem~6.3]{WZ26}. Under positive Ricci curvature and a
positive lower scalar curvature bound, Talipov
\cite[Theorem~1.2]{Talipov26} obtained upper area bounds for four
distinct minimal two-spheres.

Colding and Hingston constructed, on any three-manifold, a nonempty open set of
metrics for each of which there are embedded stable minimal tori with
areas tending to infinity, along which the integrals of the positive
part of \(|\mathrm{II}|^2+\operatorname{Ric}(\nu,\nu)\) stay bounded
away from zero \cite[Theorem~0.5]{ColdingHingston}. These tori have
index zero. Colding and Hingston used this open set to show that
integral bounds for this potential cannot by themselves yield index
bounds for generic metrics. Kramer obtained a nonempty open set of metrics with stable
embedded minimal two-spheres of arbitrarily large area \cite{Kramer}.
These metrics contain stable two-spheres. By contrast, the examples of unbounded index in
\cite{HNR,ColdingHingston,CDL} are constructed for individual metrics.
The examples of Colding and De Lellis include genus zero and positive
scalar curvature on spherical space forms; there the singular points of
the limit laminations lie on a strictly stable two-sphere, so these
metrics do not satisfy condition~(1) of Conjecture~\ref{conj:meeks}.
Theorem~\ref{thm:main} shows that unbounded index in genus zero
persists on a nonempty open set of metrics of positive scalar
curvature on which condition~(1) holds; this open set contains metrics
with bumpy lift.

We consider the sufficiency direction of Conjecture~\ref{conj:meeks}
on \(\mathbb{RP}^3\), namely the implication from condition~(1) to
condition~(2). Its residual formulation asks that this implication hold
on a set containing a countable intersection of \(C^\infty\)-open dense
subsets of the full metric space.

For the construction we use logarithmic and dipole solutions of
the Jacobi equation, as in the linearized doubling method of
Kapouleas and McGrath \cite{KM}. Chu and Stern used Green function
interactions to construct doublings of closed two-sided embedded
index-one minimal surfaces for generic metrics. The doubling
sequence has unbounded genus and converges as varifolds to the
original surface with multiplicity two \cite[Theorem~1.1]{CS}. In the free boundary setting, Kapouleas
and Zou joined catenoidal annuli and disks to obtain genus-zero
minimal surfaces in the Euclidean ball with arbitrarily many
boundary components \cite[Theorem~1.1]{KZ}.

We choose a reference metric on the cover whose only connected
closed stable embedded minimal surface is an antipodally invariant
two-sphere. This sphere is strictly stable and persists under
perturbations. Its uniqueness gives the absence of stable embedded
minimal two-spheres on the base, as explained in
Remark~\ref{rem:cover}. We join two disks by a chain of annular
sheets and catenoidal necks. The resulting surface has genus zero,
and each neck contributes a negative direction to the second
variation. The matching estimates are uniform in the number of
necks on a common open set of metrics.

Let \(\pi\colon\mathbb S^3\to\mathbb{RP}^3\) be the standard
double cover.

\begin{theorem}\label{thm:main}
There is a nonempty open set \(\mathcal U\) in the space of all
smooth Riemannian metrics on \(\mathbb{RP}^3\), endowed with the
\(C^\infty\) topology, with the following properties.
\begin{enumerate}
\item For every \(g\in\mathcal U\), the manifold
\((\mathbb{RP}^3,g)\) has positive scalar curvature and contains
no stable embedded minimal two-sphere.
\item For every \(g\in\mathcal U\) and every integer \(N\ge1\),
the manifold \((\mathbb S^3,\pi^*g)\) contains an antipodally
invariant embedded minimal two-sphere of Morse index at least
\(2N\).
\end{enumerate}
Moreover, the metrics \(g\in\mathcal U\) for which \(\pi^*g\) is
bumpy form a residual subset of \(\mathcal U\).
\end{theorem}

In particular, any metric in this residual subset gives a bumpy
counterexample, with bumpiness on the base following from
Lemma~\ref{lem:white}.

\begin{remark}\label{rem:cover}
The stable two-sphere condition in Conjecture~\ref{conj:meeks} is imposed on
the base \(M\) \cite[Conjecture~3.26, p.~468]{Meeks}.
For \(g\in\mathcal U\), the lifted metric has a strictly stable
antipodally invariant two-sphere \(S_g\), given by
Lemma~\ref{lem:stable-open}. The restriction of \(\pi\) to \(S_g\)
is a two-sheeted covering of an embedded one-sided minimal
projective plane. The second variation of a normal field on this
plane is half that of its lift to \(S_g\), so the plane is stable.
An embedded stable minimal two-sphere in the base would
lift to two disjoint isometric stable spheres, contrary to the
uniqueness of \(S_g\). Thus our metrics satisfy Meeks's sphere
condition on the base. A condition excluding stable embedded
minimal two-spheres in the cover, or stable embedded minimal
projective planes in the base, would exclude these metrics.

The spheres in part~(2) of Theorem~\ref{thm:main} also descend to
embedded one-sided minimal projective planes. Their genus and Morse
index in the theorem are computed on the cover, as in
Conjectures~\ref{conj:pr} and~\ref{conj:meeks}
\cite[pp.~467--468]{Meeks}.
\end{remark}

The space of smooth metrics is an open subset of the Fr\'echet space
of smooth symmetric two-tensors. Hence it is completely metrizable, and
so is its open subset \(\mathcal U\); in particular, \(\mathcal U\) is a
Baire space. If the sufficiency direction of
Conjecture~\ref{conj:meeks} held on a residual subset of the full metric space,
that set would restrict to a residual subset of \(\mathcal U\) and
would meet the residual set of metrics with bumpy lift there.
At such a metric, Theorem~\ref{thm:main} gives both the absence of
stable embedded minimal two-spheres on the base and unbounded Morse
index in genus zero on the cover, contradicting that implication.

Section~\ref{sec:preliminaries} constructs the reference metric and
locates the Green kernel minima used to place successive necks.
Section~\ref{sec:local} solves the local graph equations and matches
the higher Fourier modes. Section~\ref{sec:global} completes the
matching, proves embeddedness and the index bound, and applies
White's theorem. Table~\ref{tab:parameters} lists the parameters,
and Figure~\ref{fig:chain} shows the chain of pieces.

\section{Preliminaries}\label{sec:preliminaries}

Let \(A\) be the antipodal involution of the cover \(\pi\),
and write \(\widetilde g=\pi^*g\) for the lift of a metric on
\(\mathbb{RP}^3\). For a two-sided minimal surface with unit
normal \(\nu\), we use the Jacobi operator
\[
 P=-\Delta-\bigl(|\mathrm{II}|^2+
        \operatorname{Ric}_{\widetilde g}(\nu,\nu)\bigr).
\]
Thus \(P\) is the linearization of the scalar mean curvature
\(\operatorname{div}\nu\) under normal graphs, and the
second variation on a normal displacement \(u\) is
\(\int uPu\). A metric is \emph{bumpy} if every closed
immersed minimal submanifold has no nonzero Jacobi fields
\cite[Theorem 2.1]{White}.

\subsection{The reference metric}

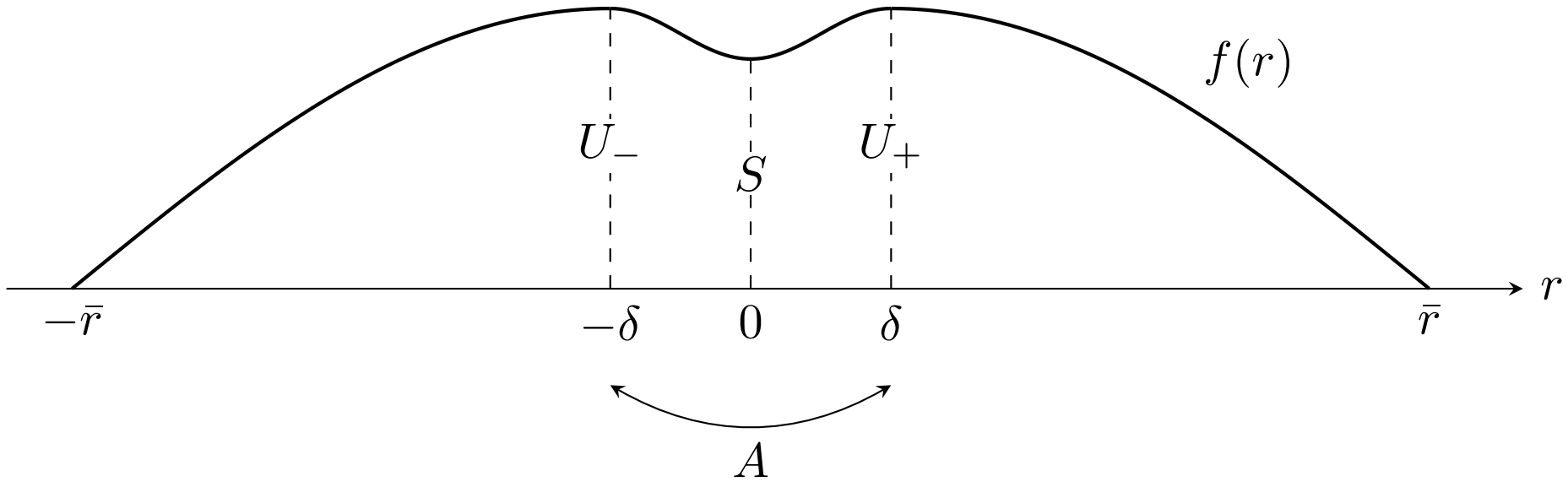
\begin{figure}[htbp]
\centering
\begin{tikzpicture}[x=2.2cm,y=1.8cm,>=stealth]
\draw[->] (-2.65,0) -- (2.75,0) node[right] {\(r\)};
\draw[dashed] (0,0) -- (0,1);
\draw[dashed] (0.5,0) -- (0.5,1.22);
\draw[dashed] (-0.5,0) -- (-0.5,1.22);
\draw[thick,domain=-0.5:0.5,samples=60]
  plot (\x,{1+0.11*(1-cos(deg(pi*\x/0.5)))});
\draw[thick,domain=0.5:2.41637,samples=60]
  plot (\x,{1.22*cos(deg((\x-0.5)/1.22))});
\draw[thick,domain=-2.41637:-0.5,samples=60]
  plot (\x,{1.22*cos(deg((-\x-0.5)/1.22))});
\node[fill=white,inner sep=1pt] at (0,0.5) {\(S\)};
\node[fill=white,inner sep=1pt] at (0.5,0.62) {\(U_+\)};
\node[fill=white,inner sep=1pt] at (-0.5,0.62) {\(U_-\)};
\node[anchor=south west] at (1.55,0.8) {\(f(r)\)};
\node[below] at (0,0) {\(0\)};
\node[below] at (0.5,0) {\(\delta\)};
\node[below] at (-0.5,0) {\(-\delta\)};
\node[below] at (2.41637,0) {\(\bar r\)};
\node[below] at (-2.41637,0) {\(-\bar r\)};
\draw[<->] (-0.5,-0.42) to[bend right=30] node[below] {\(A\)} (0.5,-0.42);
\end{tikzpicture}
\caption{Schematic graph of the warping function \(f\) of the reference
metric \(dr^2+f(r)^2g_{\mathbb S^2}\), with the band \(|r|\le\delta\)
enlarged. The level spheres \(S=\{r=0\}\) and \(U_\pm=\{r=\pm\delta\}\)
are minimal: \(S\) is strictly stable and \(U_\pm\) have index one. The
caps close smoothly at \(r=\pm\bar r\), and \(A(r,x)=(-r,-x)\).}
\label{fig:profile}
\end{figure}

Fix a sufficiently small \(\kappa>0\). For small
\(\delta>0\), we construct an even function \(f\) with
\begin{equation}\label{eq:model-profile}
\begin{aligned}
 f(r)&=\cosh(\sqrt\kappa\,r)
     &&\text{for }|r|\le 0.35\delta,\\
 f(r)&=c_\delta\cos\bigl(\sqrt{2\kappa}(|r|-\delta)\bigr)
     &&\text{for }0.65\delta\le |r|\le 1.35\delta,
\end{aligned}
\end{equation}
where \(c_\delta=1+O(\kappa\delta^2)\). For the number
\(\bar r>\delta\) determined in the proof of
Lemma~\ref{lem:model-metric}, the metric
\begin{equation}\label{eq:model-metric}
 \widetilde g_*=dr^2+f(r)^2g_{\mathbb S^2}
\end{equation}
on \((-\bar r,\bar r)\times\mathbb S^2\) extends smoothly over the two
ends, each of which is collapsed to a point (Figure~\ref{fig:profile}). The resulting
manifold is \(\mathbb S^3\). In these coordinates \(A(r,x)=(-r,-x)\).
We write \(S=\{r=0\}\) and \(U_\pm=\{r=\pm\delta\}\).

\begin{lemma}\label{lem:model-metric}
The metric \(\widetilde g_*\) has positive scalar curvature.
Its only connected closed stable embedded minimal surface
is \(S\), and \(S\) is strictly stable. The spheres \(U_+\)
and \(U_-\) are antipodal images of one another and are
nondegenerate minimal spheres of index one.
\end{lemma}

\begin{proof}
Choose a smooth function \(\zeta_0:\mathbb R\to[0,1]\) that is
one on \((-\infty,0.35]\) and zero on \([0.65,\infty)\). Set
\(f(0)=1\), and for \(0\le r\le\delta\) define
\[
\begin{aligned}
f'(r)={}&\zeta_0\Bigl(\frac{r}{\delta}\Bigr)
       \sqrt{\kappa}\sinh(\sqrt{\kappa}\,r)\\
 &+\Bigl(1-\zeta_0\Bigl(\frac{r}{\delta}\Bigr)\Bigr)
       c_\delta\sqrt{2\kappa}
       \sin\bigl(\sqrt{2\kappa}(\delta-r)\bigr).
\end{aligned}
\]
The equation \(1+\int_0^\delta f'(r)\,dr=c_\delta\)
is linear in \(c_\delta\). The integral of the first term
and the integral of the coefficient of \(c_\delta\) are
both \(O(\kappa\delta^2)\). Hence there is a unique solution, and it satisfies
\(c_\delta=1+O(\kappa\delta^2)\). The initial value and the
value at \(r=\delta\) give the two formulas in
\eqref{eq:model-profile}. We have \(f'(r)>0\) for
\(0<r<\delta\).

To close the positive end, use
\(f_0(r)=c_\delta\cos(\sqrt{2\kappa}(r-\delta))\)
as the initial profile. On \([1.35\delta,1.45\delta]\)
we interpolate the function \(-\frac{f_0''}{f_0}=2\kappa\) to a
constant \(\eta\in[\frac{1}{4},4]\), using a fixed smooth cutoff
of the rescaled interval; we denote the resulting function by
\(\Lambda_\eta\). Solve \(f''=-\Lambda_\eta f\) with the data of
\(f_0\) at \(1.35\delta\). Integrating this equation over an
interval of length \(0.1\delta\) gives \(f=1+O(\delta^2)\) and
\(f'=O(\delta)\), uniformly in \(\eta\). In particular \(f>0\),
and strict concavity keeps \(f'<0\). At \(1.45\delta\)
the quantity \((f')^2+\eta f^2=\eta+O(\delta^2)\) depends
continuously on \(\eta\). Choose \(\eta\) so that this quantity
equals one, and continue with \(f''=-\eta f\) up to its first
zero \(\bar r\). Near \(\bar r\) the solution is
\[
 f(r)=\frac{1}{\sqrt{\eta}}\sin\bigl(\sqrt{\eta}(\bar r-r)\bigr).
\]
This gives a smooth round cap. Even reflection gives
the negative end and
identifies \(A\) with the standard antipodal map.

For \eqref{eq:model-metric}, the radial and tangential
sectional curvatures are \(-\frac{f''}{f}\) and
\(\frac{1-(f')^2}{f^2}\), respectively. These formulas
follow from \(\nabla_X\partial_r=\frac{f'}{f}X\) for
\(X\) tangent to a level sphere and the Gauss equation
on that sphere. Thus
\[
 R_{\widetilde g_*}
   =\frac{2(1-(f')^2)}{f^2}-\frac{4f''}{f}.
\]
For \(|r|\le\delta\), differentiation of the formula for
\(f'\) gives \(f=1+O(\kappa\delta^2)\),
\(f'=O(\kappa\delta)\), and \(f''=O(\kappa)\).
Choosing \(\kappa\) small gives positive scalar curvature
there. For \(\delta<|r|<\bar r\), we have \(f''<0\) and
\(|f'|<1\), since \(f'\) decreases from \(0\) to \(-1\)
on the positive cap. On the caps, where \(f''=-\eta f\) and
\((f')^2+\eta f^2=1\), the metric has constant sectional
curvature \(\eta>0\).

A level sphere is minimal precisely when \(f'=0\). The
three minimal levels are totally geodesic, with Jacobi
operator \(-\Delta+\frac{2f''}{f}\). On \(S\) this is
\(-\Delta+2\kappa\). On each \(U_\pm\) the lowest eigenvalue is \(-4\kappa\), which is
simple, and the next eigenvalue is
\(\frac{2}{f(\delta)^2}-4\kappa>0\).
This proves the asserted stability and index of the three
minimal levels.

Every connected closed embedded surface in \(\mathbb S^3\)
separates and is two-sided. Indeed, a nonseparating
hypersurface would have odd mod-two intersection with a
loop, contrary to \(H_1(\mathbb S^3;\mathbb Z_2)=0\).
Let \(\Sigma\) be a connected closed stable embedded
minimal surface, and let \(X\) be a rotational Killing field.
The flow of \(X\) preserves minimality, so
\(P\langle X,\nu\rangle=0\). The divergence theorem on
one side of \(\Sigma\) gives
\(\int_\Sigma\langle X,\nu\rangle=0\). If \(\langle X,\nu\rangle\)
were not identically zero, the kernel of \(P\) would be nonzero;
stability would then place it at the first eigenvalue, which is simple
with a positive eigenfunction, contradicting the vanishing of the
integral. Hence \(\langle X,\nu\rangle=0\). All rotational
Killing fields are tangent to \(\Sigma\). The orbit of a
nonpole point is an entire level sphere, both open in
\(\Sigma\) by equality of dimensions and closed by
compactness. Thus \(\Sigma\) is a level sphere, and the
spectral calculation leaves \(S\).
\end{proof}

The three Jacobi operators have a uniform gap about zero
as \(\delta\) decreases, with \(\kappa\) fixed. On the exact
bands in \eqref{eq:model-profile}, all fixed-order
derivatives of \(f\) are bounded uniformly. In the inner
interpolation \(0.35\delta\le |r|\le0.65\delta\),
differentiation gives
\(|\partial_r^j(f-1)|\le C_j\kappa\delta^{2-j}\).
On the cap interpolation, \(\Lambda_\eta'\) is \(O(\delta^{-1})\).
It follows from \(f''=-\Lambda_\eta f\) that in product charts on
a fixed neighborhood of the transition regions the metric
has a uniform \(C^2\) bound, and its third derivatives
are \(O(\delta^{-1})\).

\subsection{Stable spheres and the Green kernel under perturbation}

\begin{lemma}\label{lem:stable-open}
There is a \(C^\infty\)-open neighborhood \(\mathcal U\) of the
quotient metric of \(\widetilde g_*\) such that, for every
\(g\in\mathcal U\), the lifted metric \(\widetilde g\) has
positive scalar curvature. The spheres \(S,U_\pm\)
continue as minimal spheres \(S_g,U_{\pm,g}\), with the same
indices, and satisfy \(A(S_g)=S_g\) and
\(A(U_{+,g})=U_{-,g}\). The sphere \(S_g\) is the only connected
closed stable embedded minimal surface in the cover.
In particular, \(g\) has no stable embedded minimal two-sphere.
\end{lemma}

\begin{proof}
Since the three Jacobi operators are invertible, the implicit
function theorem for normal graphs gives the three
continuations. Their indices
are constant by the spectral gap and continuity of eigenvalues.
Since \(A\) is an isometry of every lifted metric, uniqueness
of each continuation gives the two symmetry identities.
Scalar curvature stays positive in a sufficiently small
neighborhood.

Let \(\varphi_g>0\) be the first eigenfunction on \(S_g\), with
\(\int_{S_g}\varphi_g^2=1\). After pullback to \(S\), the eigenvalue
equation and the normalization have invertible linearization
because the first eigenvalue is simple and isolated. The implicit
function theorem gives continuity in \(C^{2,\alpha}\). The model
eigenfunction is a positive constant, so both \(\inf\varphi_g\) and
\(\lambda_1(P)\) have positive lower bounds near the model.

The normal graphs of \(t\varphi_g\) foliate a common neighborhood
of \(S_g\). Their mean curvature, with normal pointing towards
increasing \(t\), has derivative \(P\varphi_g=\lambda_1(P)\varphi_g>0\)
at \(t=0\). By continuity of the linearization in \(t\), it has
the sign of \(t\) on a smaller common neighborhood. At an extremum
of \(t\) on a minimal surface, the intrinsic Laplacian of \(t\)
equals the tangent leaf's mean curvature times \(|\nabla t|\).
This excludes a positive maximum and a negative minimum, so a
closed minimal surface in that neighborhood must be \(S_g\).

Suppose a sequence of metrics converging smoothly to
\(\widetilde g_*\) has additional connected closed
stable embedded minimal surfaces \(\Sigma_j\). Each
\(\Sigma_j\) is two-sided. Testing stability with the constant function \(1\) and
using the Gauss equation gives
\[
 \int_{\Sigma_j}\bigl(R_{\widetilde g_j}
                 +|\mathrm{II}_{\Sigma_j}|^2\bigr)
 \le 2\int_{\Sigma_j}K_{\Sigma_j}
 =4\pi\chi(\Sigma_j).
\]
Thus \(\Sigma_j\) is a sphere and
\(\inf R_{\widetilde g_j}\operatorname{Area}_{\widetilde g_j}
(\Sigma_j)\le8\pi\). The stable curvature estimate
\cite{Schoen} gives a uniform curvature bound for
these varying metrics. Apply compactness for bounded
area and index under smoothly varying ambient metrics
\cite[Theorem A.6]{Sharp}. The curvature bound gives
smooth graphical convergence up to multiplicity. The limit is
two-sided in \(\mathbb S^3\). For a compactly supported normal
variation on the limit, pull it back by the graphical projection
and divide the resulting stability inequality by the number of
sheets. Passing to the limit gives stability. Lemma~\ref{lem:model-metric}
identifies the limit with \(S\). The supports converge in Hausdorff
distance. Indeed, a sequence of points a fixed distance from \(S\)
would give by monotonicity a uniform lower area bound in a ball
disjoint from \(S\), contrary to varifold convergence. Hence
\(\Sigma_j\) lies in the tubular neighborhood of \(S_{g_j}\)
for large \(j\), a contradiction.

An embedded two-sphere in \(\mathbb{RP}^3\) lifts to two
disjoint spheres, both isometric to the original. If it
were a stable minimal two-sphere, both lifts would be
stable, contrary to uniqueness in the cover.
\end{proof}

On \(S_g\), let \(G_g(p,x)\) be the Green kernel of \(P\)
with the normalization \(P_xG_g(p,x)=2\pi\boldsymbol\delta_p\),
where \(\boldsymbol\delta_p\) denotes the Dirac mass at \(p\)
(not to be confused with the parameter \(\delta\)).
The zeroth-order coefficient of \(P\) is positive after
we shrink \(\mathcal U\), since it is \(2\kappa\) in the
model. The maximum principle and self-adjointness give
positivity and symmetry of \(G_g\). We compare the kernels
using the normal graph parametrizations of \(S_g\).
Off the diagonal the kernels and their derivatives depend
continuously on the metric. This follows by subtracting
a local logarithmic parametrix, applying continuity of
the inverses at the invertible reference operator, and
using interior elliptic estimates \cite[Chapters 5, 6, and 9]{GT}.
Invariance of \(P\) under \(A\) gives
\(G_g(Ap,Ax)=G_g(p,x)\).

\begin{lemma}\label{lem:green-minimum}
After shrinking \(\mathcal U\), for each \(p\in S_g\) the
function \(x\mapsto G_g(p,x)\) has a unique minimum in a
fixed small neighborhood of \(Ap\). Its location \(q_g(p)\)
is smooth in \(p\) and satisfies \(q_g(Ap)=Aq_g(p)\).
The Hessian in \(x\) is uniformly positive definite at
\(q_g(p)\).
\end{lemma}

\begin{proof}
In the model the kernel is a radial function \(v(\theta)\)
on the unit sphere, with \(\theta=d(p,x)\). Off the pole,
\((\sin\theta\,v'(\theta))'=2\kappa\sin\theta\,v(\theta)\).
Integrating from \(\theta\) to \(\pi\) and using \(v>0\)
gives \(v'(\theta)<0\) for \(0<\theta<\pi\).
Smooth rotational symmetry and the equation at the
antipode give
\[
 v(\pi-s)=v(\pi)+\frac{\kappa v(\pi)}{2}s^2+O(s^4).
\]
The Hessian there is \(\kappa v(\pi)g_{\mathbb S^2}>0\).
Fix a small normal coordinate ball where the Hessian
of \(v\) stays positive definite. Off-diagonal continuity
of the Green kernel and the implicit function theorem
give a smooth critical point of \(G_g(p,\cdot)\) in that
ball, uniformly in \(p\). Positivity of its Hessian on the
ball gives uniqueness there. Equivariance of the kernel
then gives \(q_g(Ap)=Aq_g(p)\).
\end{proof}

\section{Local solutions and matching on the cylinders}\label{sec:local}

Throughout the construction, the constants are chosen in the
following order. We first fix \(\kappa\), the exponents
\(\beta\) and \(\alpha\), and the radii of the parameter boxes
in Section~\ref{sec:global}. We then choose \(\delta\) and
the metric neighborhood \(\mathcal U\) as in
Section~\ref{sec:open}. Unless stated
otherwise, \(C\) and \(c\) denote positive constants that are
independent of \(\delta\), of the number of necks, and of the
metric in \(\mathcal U\). Table~\ref{tab:parameters} lists the main
parameters.

\begin{table}[ht]
\centering
\small
\begin{tabular}{lp{0.6\textwidth}}
\hline
Symbol & Meaning\\
\hline
\(\kappa\) & curvature parameter of the reference metric, fixed first\\
\(\delta\) & distance from \(S\) to \(U_\pm\) in the reference metric\\
\(N\) & number of necks on the positive side, with \(2N\) necks in total\\
\(a_i\), \(a_0=\delta\) & waist radius of the \(i\)-th neck\\
\(R_i=a_i^\beta\), \(\beta=\frac35\) & cut radius of the \(i\)-th neck\\
\(T_i=\arcosh\frac{R_i}{a_i}\) & the ends of the \(i\)-th neck lie at \(s=\pm T_i\)\\
\(\alpha\in(0,\frac14)\) & H\"older exponent\\
\(p_i\in S\) & point where the axis of the \(i\)-th neck meets \(S\)\\
\(b_i^\pm=a_i(1+e_i^\pm)\) & residues of the logarithmic data at the two ends\\
\(d_i^\pm\) & dipole coefficients at the two ends\\
\(c_i\), \(k_i\) & height of the waist center and tilt of the neck axis\\
\(h_i\) & \(|c_i|+|k_i|\) for \(i\ge2\), with \(\delta\) also included in \(h_1\)\\
\(t_i\) & scale parameters in the waist equations \eqref{eq:scales}\\
\(q_g(p)\) & minimum point of \(G_g(p,\cdot)\) near \(Ap\) (Lemma~\ref{lem:green-minimum})\\
\(a_*\), \(r_*\), \(L\) & smallest waist and cut radius on a sheet, and \(L=1+|\log a_*|\)\\
\hline
\end{tabular}
\caption{The main parameters of the construction.}\label{tab:parameters}
\end{table}

\begin{figure}[htbp]
\centering
\begingroup
\setlength{\unitlength}{0.83pt}
\linethickness{0.55pt}
\newcommand{\chainneck}{%
  \qbezier(0,10)(9,10)(13,5)
  \qbezier(13,5)(18,1)(23,5)
  \qbezier(23,5)(27,10)(36,10)
  \qbezier(0,-10)(9,-10)(13,-5)
  \qbezier(13,-5)(18,-1)(23,-5)
  \qbezier(23,-5)(27,-10)(36,-10)}
\newcommand{\chainrim}{\multiput(0,-10)(0,4){5}{\line(0,1){2}}}
\begin{picture}(424,80)(0,-35)
\qbezier(14,0)(14,10)(29,10)
\qbezier(14,0)(14,-10)(29,-10)
\put(29,10){\line(1,0){13}}
\put(29,-10){\line(1,0){13}}
\put(42,0){\chainneck}
\put(42,0){\chainrim}
\put(78,0){\chainrim}
\put(78,10){\line(1,0){22}}
\put(78,-10){\line(1,0){22}}
\put(119,0){\makebox(0,0){\(\cdots\)}}
\put(139,10){\line(1,0){22}}
\put(139,-10){\line(1,0){22}}
\put(161,0){\chainneck}
\put(161,0){\chainrim}
\put(197,0){\chainrim}
\put(197,10){\line(1,0){32}}
\put(197,-10){\line(1,0){32}}
\put(229,0){\chainneck}
\put(229,0){\chainrim}
\put(265,0){\chainrim}
\put(265,10){\line(1,0){22}}
\put(265,-10){\line(1,0){22}}
\put(307,0){\makebox(0,0){\(\cdots\)}}
\put(326,10){\line(1,0){22}}
\put(326,-10){\line(1,0){22}}
\put(348,0){\chainneck}
\put(348,0){\chainrim}
\put(384,0){\chainrim}
\put(384,10){\line(1,0){13}}
\put(384,-10){\line(1,0){13}}
\qbezier(397,10)(412,10)(412,0)
\qbezier(397,-10)(412,-10)(412,0)
\put(30,25){\makebox(0,0){\(\scriptstyle A(V_0)\)}}
\put(89,25){\makebox(0,0){\(\scriptstyle A(V_1)\)}}
\put(150,25){\makebox(0,0){\(\scriptstyle A(V_{N-1})\)}}
\put(213,25){\makebox(0,0){\(\scriptstyle V_N\)}}
\put(276,25){\makebox(0,0){\(\scriptstyle V_{N-1}\)}}
\put(337,25){\makebox(0,0){\(\scriptstyle V_1\)}}
\put(396,25){\makebox(0,0){\(\scriptstyle V_0\)}}
\put(60,-24){\makebox(0,0){\(\scriptstyle a_1\)}}
\put(179,-24){\makebox(0,0){\(\scriptstyle a_N\)}}
\put(247,-24){\makebox(0,0){\(\scriptstyle a_N\)}}
\put(366,-24){\makebox(0,0){\(\scriptstyle a_1\)}}
\end{picture}
\endgroup
\caption{Schematic picture of the chain for \(N\ge3\), with
intermediate pieces indicated by dots; heights and positions are not to
scale. The outer pieces \(V_0\) and \(A(V_0)\) are disks over \(U_+\)
and \(U_-\), and all other sheets are graphs over \(S\); \(V_N\) is the
common central annular sheet. Each narrow passage is a neck. The
labelled waist radii decrease from \(a_1\) to \(a_N\) toward the center
on either side. The dashed lines mark the two matching circles of each
neck. For shorter chains only the corresponding pieces are retained.}
\label{fig:chain}
\end{figure}
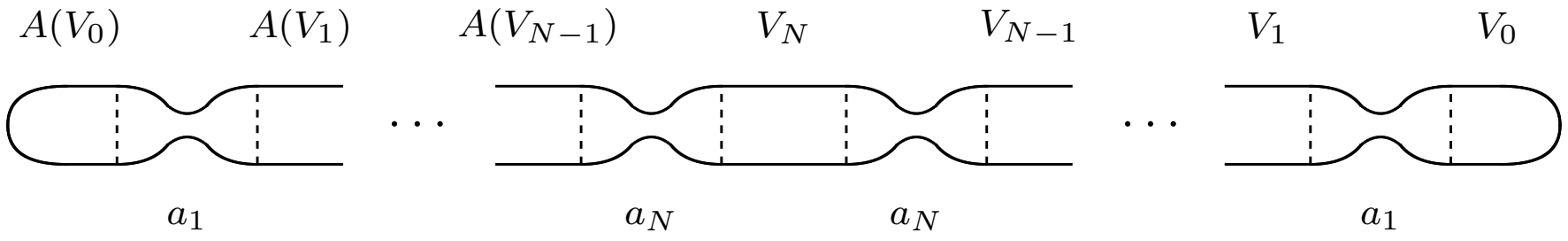

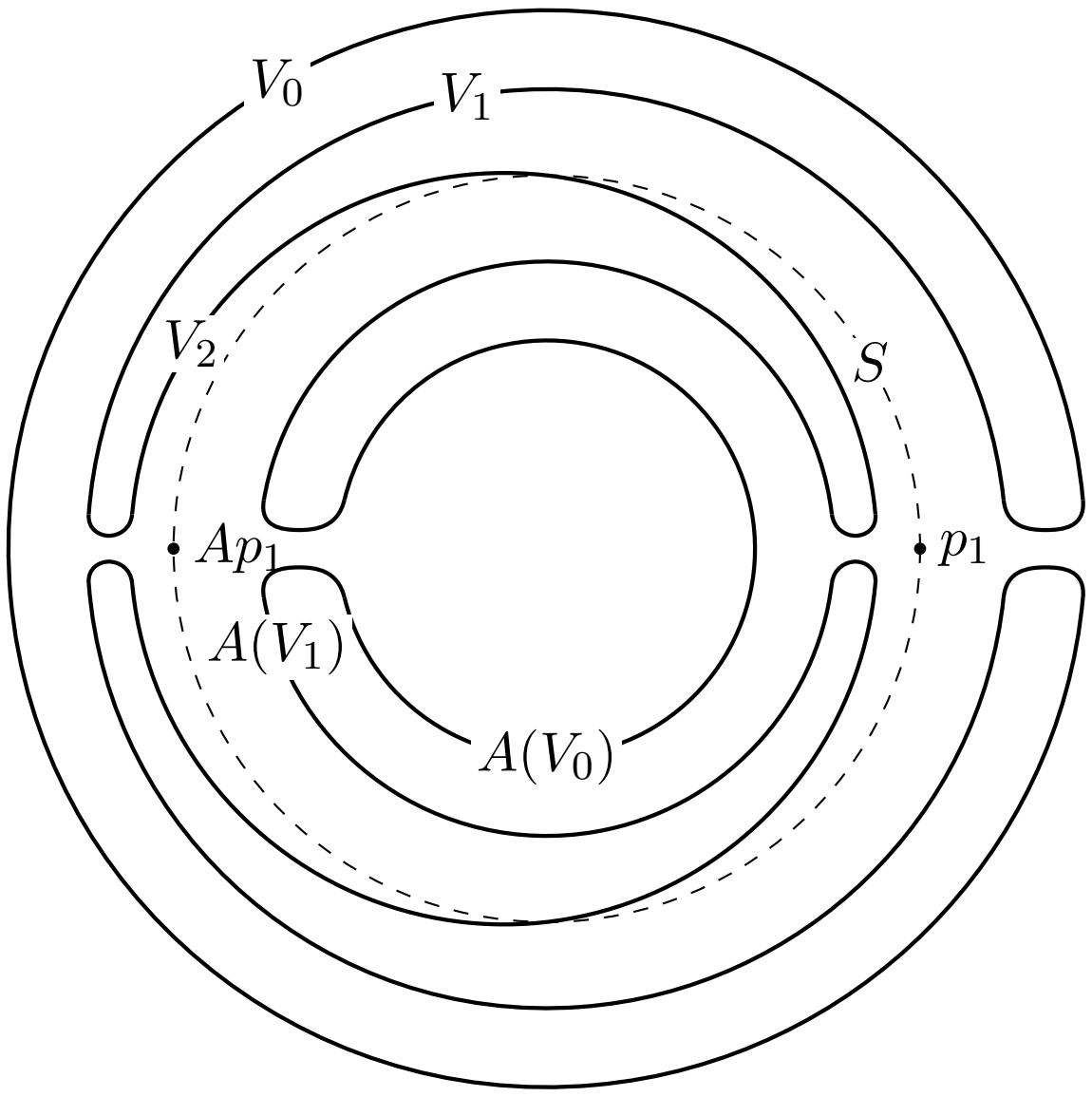
\begin{figure}[htbp]
\centering
\begin{tikzpicture}[scale=1.0]
\draw[dashed] (0,0) circle (2.6);
\draw[thick] (5.202:3.75) arc[start angle=5.202,end angle=354.798,radius=3.75];
\draw[thick] (6.099:3.2) arc[start angle=6.099,end angle=175.699,radius=3.2];
\draw[thick] (184.301:3.2) arc[start angle=184.301,end angle=353.901,radius=3.2];
\draw[thick,domain=5.985:175.251,samples=90] plot (\x:{2.6-0.3*cos(\x)});
\draw[thick,domain=184.749:354.015,samples=90] plot (\x:{2.6-0.3*cos(\x)});
\draw[thick] (6.892:2) arc[start angle=6.892,end angle=170.212,radius=2];
\draw[thick] (189.788:2) arc[start angle=189.788,end angle=353.108,radius=2];
\draw[thick] (193.561:1.45) arc[start angle=193.561,end angle=526.439,radius=1.45];
\draw[thick] (3.735,0.34) .. controls (3.752,0.148) and (3.596,0.13) .. (3.475,0.13) .. controls (3.354,0.13) and (3.202,0.149) .. (3.182,0.34);
\draw[thick] (3.735,-0.34) .. controls (3.752,-0.148) and (3.596,-0.13) .. (3.475,-0.13) .. controls (3.354,-0.13) and (3.202,-0.149) .. (3.182,-0.34);
\draw[thick] (-3.191,-0.24) .. controls (-3.199,-0.135) and (-3.116,-0.09) .. (-3.05,-0.09) .. controls (-2.984,-0.09) and (-2.898,-0.135) .. (-2.889,-0.24);
\draw[thick] (-3.191,0.24) .. controls (-3.199,0.135) and (-3.116,0.09) .. (-3.05,0.09) .. controls (-2.984,0.09) and (-2.898,0.135) .. (-2.889,0.24);
\draw[thick] (2.289,0.24) .. controls (2.3,0.136) and (2.216,0.09) .. (2.15,0.09) .. controls (2.084,0.09) and (1.998,0.136) .. (1.986,0.24);
\draw[thick] (2.289,-0.24) .. controls (2.3,-0.136) and (2.216,-0.09) .. (2.15,-0.09) .. controls (2.084,-0.09) and (1.998,-0.136) .. (1.986,-0.24);
\draw[thick] (-1.971,-0.34) .. controls (-2.004,-0.15) and (-1.846,-0.13) .. (-1.725,-0.13) .. controls (-1.604,-0.13) and (-1.455,-0.153) .. (-1.41,-0.34);
\draw[thick] (-1.971,0.34) .. controls (-2.004,0.15) and (-1.846,0.13) .. (-1.725,0.13) .. controls (-1.604,0.13) and (-1.455,0.153) .. (-1.41,0.34);
\fill (0:2.6) circle (1.2pt) node[right] {\(p_1\)};
\fill (180:2.6) circle (1.2pt) node[right] {\(Ap_1\)};
\node[fill=white,inner sep=1pt] at (30:2.6) {\(S\)};
\node[fill=white,inner sep=1pt] at (120:3.75) {\(V_0\)};
\node[fill=white,inner sep=1pt] at (100:3.2) {\(V_1\)};
\node[fill=white,inner sep=1pt] at (150:2.86) {\(V_2\)};
\node[fill=white,inner sep=1pt] at (200:2.0) {\(A(V_1)\)};
\node[fill=white,inner sep=1pt] at (270:1.45) {\(A(V_0)\)};
\end{tikzpicture}
\caption{Schematic section of the sphere constructed for \(N=2\), along
a great circle of \(S\) through \(p_1\) and \(Ap_1\). The radial
coordinate is the signed normal height over \(S\), exaggerated; the
dashed circle is \(S\). The sheets \(V_1\), \(V_2\) and \(A(V_1)\) are
graphs over \(S\), while \(V_0\) and \(A(V_0)\) are graphs over \(U_+\)
and \(U_-\). The necks lie alternately near \(p_1\) and \(Ap_1\), and the
central sheet \(V_2\) changes sign. The antipodal map acts by rotation
through \(\pi\) combined with reflection in \(S\).}
\label{fig:section}
\end{figure}

Fix \(g\in\mathcal U\), and write \(S,U_\pm\) for
\(S_g,U_{\pm,g}\) in this section and the next. We construct
the pieces on the side of \(S\) containing \(U_+\) and reflect
them by \(A\). Each sheet is a graph over its reference sphere.
The exterior sheet is a graph over \(U_+\) with one disk
removed. We join it by a chain of necks to the central sheet, a graph
over \(S\) with two disks removed. Each intervening sheet is also a
graph over \(S\) with two disks removed. We write \(V_0,\ldots,V_N\)
for the sheets from the exterior disk to the central sheet, so neck
\(i\) joins \(V_{i-1}\) to \(V_i\). The reflected chain has the same
central sheet \(V_N\), as in Figures~\ref{fig:chain} and~\ref{fig:section}. The estimates
below are uniform in \(N\) and in the allowed parameters and metrics.
We use \(o(1)\) with this uniform meaning as \(\delta\to0\).

\subsection{Neck coordinates and the linear height functions}

Number the necks from \(U_+\) towards the central sheet. The
\(i\)-th neck has waist radius \(a_i\) and cut radius \(R_i=a_i^\beta\),
where \(\beta=\frac{3}{5}\). We fix \(0<\alpha<\frac{1}{4}\). The waist
equations \eqref{eq:scales} will give
\begin{equation}\label{eq:regime}
 a_i\log\frac{2}{a_i}\asymp a_{i-1},
 \qquad i=1,\ldots,N,\qquad a_0=\delta .
\end{equation}
They give decreasing waists for \(a_1\) small, with comparison
constants independent of \(N\). On one sheet let \(a_*\) be the
smallest waist at its rims, \(r_*=a_*^\beta\), and \(L=1+|\log a_*|\).
Then at either rim
\begin{equation}\label{eq:adjacent-radii}
 a_*\le a_j\le C a_*L,\qquad r_*\le R_j\le C r_* L^\beta .
\end{equation}
This follows from \eqref{eq:regime} for consecutive waists. It
also holds on the exterior disk and at the two reflected rims
of the central sheet, where the radii are equal. We repeatedly use
\begin{equation}\label{eq:uniform-power-log}
 \sup_{0<a\le a_{\max}} a^\mu(1+|\log a|)^k
 \longrightarrow 0\qquad\text{as }a_{\max}\downarrow0
\end{equation}
for fixed \(\mu>0\) and \(k\ge0\).

Let \(p_i\in S=S_g\) be the intersection of the neck axis
with \(S\). The upper and lower linear graphs have singular terms
\(-b_i^+G_g(p_i,\cdot)\) and \(+b_i^-G_g(p_i,\cdot)\), respectively,
with residues \(b_i^\pm=a_i(1+e_i^\pm)\). At the first upper end we
use the Green kernel of the invertible Jacobi operator on \(U_+\),
with pole at the intersection of the axis with \(U_+\) and the
same normalization. The two poles on any single sheet stay a
fixed distance apart. At each pole we also use a pole derivative
of the Green kernel, with coefficient \(d_i^\pm=O(a_iR_i^2)\) and
principal term \(\frac{d_i^\pm\cdot x}{|x|^2}\). We call this term a
dipole. The central sheet has poles \(p_N,Ap_N\) with opposite
residues and reflected dipoles giving odd signed heights.

\begin{figure}[htbp]
\centering
\begin{tikzpicture}[x=1.6cm,y=1.6cm,>=stealth]
\draw[thick,domain=-0.5725:0.5725,samples=80] plot ({0.28*cosh(\x/0.28)},\x);
\draw[thick,domain=-0.5725:0.5725,samples=80] plot ({-0.28*cosh(\x/0.28)},\x);
\foreach \s in {1,-1} {
  \draw[thick,domain=1.1:3,samples=50]
    plot ({\s*\x},{0.28*ln(\x/0.28+sqrt((\x/0.28)^2-1))});
  \draw[thick,domain=1.1:3,samples=50]
    plot ({\s*\x},{-0.28*ln(\x/0.28+sqrt((\x/0.28)^2-1))});
  \draw[dashed] ({\s*1.1},-1.0) -- ({\s*1.1},1.0);
  \fill ({\s*1.1},0.5725) circle (1.3pt);
  \fill ({\s*1.1},-0.5725) circle (1.3pt);
}
\draw[dotted] (0,0) -- (0,1.15);
\draw[dashed] (-3.2,-1.3) -- (3.2,-1.3) node[right] {\(S\)};
\draw[<->] (0,-1.3) -- (0,0) node[midway,left] {\(c_i\)};
\draw[|<->|] (0,0) -- (0.28,0);
\node[anchor=north west] at (0.3,-0.02) {\(a_i\)};
\draw[<->] (0,-0.95) -- (1.1,-0.95) node[midway,below] {\(R_i\)};
\node[above] at (1.1,1.0) {\(|x|=R_i\)};
\node at (2.55,1.05) {\(V_{i-1}\)};
\node at (2.55,-1.05) {\(V_i\)};
\end{tikzpicture}
\caption{The \(i\)-th neck in its waist chart, in a plane through the
neck axis (schematic). The catenoid of waist radius \(a_i\) is matched
along the two rims (dots) on the cut cylinder \(|x|=R_i\) to the upper
sheet \(V_{i-1}\) and the lower sheet \(V_i\), whose logarithmic singular
terms continue the logarithmic growth of the catenoid ends. The waist
center lies at height \(c_i\) over \(S\).}
\label{fig:neck}
\end{figure}
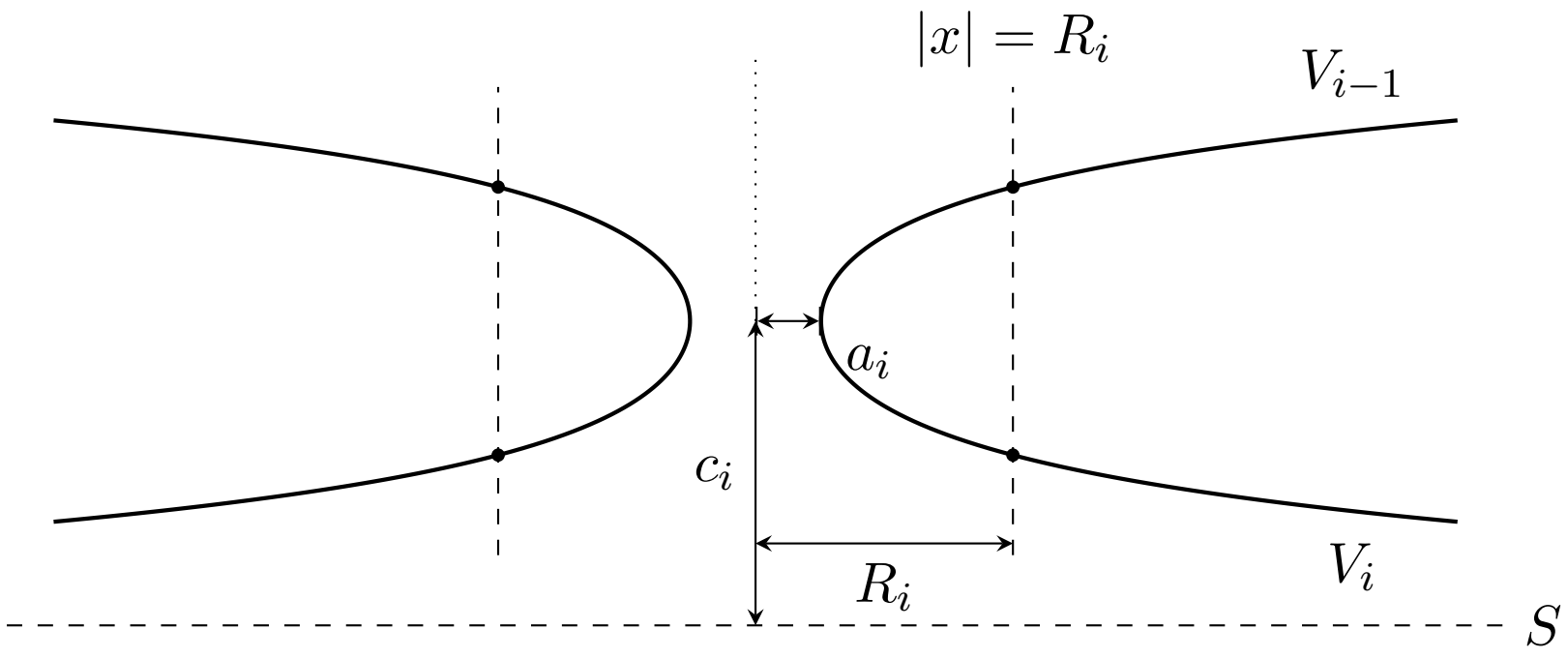

Use a common waist chart \((x,z)\) for both ends of the neck
with cut cylinder \(|x|=R_i\) (Figure~\ref{fig:neck}). Take its origin at distance
\(c_i\) along the geodesic from \(p_i\) tilted by \(k_i\). Choose the
sign of \(k_i\) so that the reference slope loses \(k_i\) to first
order in the waist frame. We have \(|c_i|+|k_i|=O(a_{i-1})\) and
\(|k_1|=O(a_1)\). At the first neck the normal separation of
\(U_+\) from \(S\) is \(\delta+O(\delta^2)\) in \(C^3\), by smooth
dependence of the spheres on the metric for fixed \(\delta\).
The first waist equation gives \(\delta^2=o(a_1)\). For a reflected
neck push the chart forward by \(A\) and reverse \(z\), which
preserves the Fourier mode spaces.

To construct the chart, parallel transport an orthonormal frame
along the tilted geodesic to the waist. In product coordinates
take the quadratic Taylor polynomial of the geodesic coordinate
map there. Its linear term is orthonormal and its quadratic term
cancels the Christoffel symbols. Thus for \(y=(x,z)\)
\begin{equation}\label{eq:metricjets}
 |\widetilde g-I|\le C|y|^2,\qquad
 |D\widetilde g|\le C|y|,\qquad |D^2\widetilde g|\le C.
\end{equation}
The uniform \(C^2\) metric bound gives positional error
\(O(|c_i|^3)\) on the axis and frame error \(O(c_i^2)\) at
\(p_i\). Adding a cubic term in \(z\) places \(p_i\) at
\((0,-c_i)\) exactly. Its coefficient is uniformly bounded
and extends smoothly at \(c_i=0\) by the integral Taylor
remainder. This term preserves \eqref{eq:metricjets}. All
choices commute with rotating the horizontal frame.

Write the reference surface as \(z=\Psi(x)\). Let
\(h_i=|c_i|+|k_i|\) for \(i\ge2\), and include \(\delta\) in \(h_1\).
At the pole \(D\Psi=O(h_i)\). The induced metric and the
vertical conversion factor \(\omega^{-1}=\langle\nu,\partial_z\rangle^{-1}\)
have values \(I+O(h_i^2)\) and \(1+O(h_i^2)\), respectively,
and first derivatives \(O(h_i)\). This follows by differentiating
the inner products of \(\partial_{x_j}+\Psi_j\partial_z\) and
using \eqref{eq:metricjets}. We use upward normals on the positive
side. The first upper pole moves by \(O(\delta|k_1|+\delta^2)\) from
its normal correspondence on \(U_+\), where the same bounds hold.
The quadratic Taylor term of \(\Psi\) has constant and second
modes on the cut circle. Its Taylor remainder is \(O(R_i^3)\)
for both the value and \(r\partial_r\), where \(r=|x|\).

In surface normal coordinates \(G_g(p,\cdot)+\log r\) has a
constant and a linear term, followed by \(O(r^{\frac32})\) in the
scaled \(C^{2,\alpha}\) norm. Indeed, applying \(P\) to a localized
\(-\log r\) and removing the point mass leaves a source
\(O(1+|\log r|)\), since the metric differs from the Euclidean
metric by \(O(r^2)\). The \(W^{2,p}\) estimate for large \(p\)
gives a \(C^{1,\frac12}\) expansion. After removing the linear
polynomial, the scaled source has \(C^{1,\alpha}\) bound
\(Cr^2(1+|\log r|)\) on annuli. The scaled Schauder estimates
give remainder \(Cr^{\frac32}\) through three derivatives
\cite[Chapters 6 and 9]{GT}. We use the Green function setup
of \cite[Section 3]{KM}.

For dependence on the pole, identify smoothly varying normal
charts by diffeomorphisms. In these charts the singular factor is
fixed and the parametrix residual and its pole derivatives are
bounded by \(C(1+|\log r|)\) in each finite \(L^p\), by the
normal-coordinate expansions. The conjugated inverses vary
smoothly as operators from \(L^p\) to \(W^{2,p}\). Evaluation of
the regular value and gradient is continuous for large \(p\), so
these coefficients vary smoothly as well. For differentiation at
fixed \(x\), the first variation of distance gives the dipole term
\(\frac{d\cdot x}{|x|^2}\). Its bounded remainder comes from the
pole derivative in moving coordinates and the spatial derivative
of the regular part. The same \(W^{2,p}\) and scaled Schauder
estimates, with the three-derivative bound above, give the
\(C^{2,\alpha}\) bound of the dipole remainder on scaled annuli.

Let \(H_i^\pm\) and \(\ell_i^\pm\) denote the regular constant
heights and gradients before subtracting \(c_i\) and \(k_i\). They
include the regular contribution from a separated logarithmic pole,
and on \(U_+\) the separation and slope of the reference surface.
Evaluate them at \(p_i\), or at its normal correspondence on
\(U_+\), before choosing the center and tilt. At the first upper
rim identify tangent spaces by the isometric part of the differential
of the normal graph map. Its difference from that differential is
\(O(\delta^2)\), as in the model, after shrinking the metric neighborhood.
Transport the frame to the actual pole along the short geodesic on
\(U_+\). This identification is independent of the initial horizontal
frame. A separated dipole contributes \(O(a_jR_j^2)\) to both regular
data by the off-diagonal kernel estimates.

We record the coordinate conversion for the estimates on the rims.
Since the first metric derivatives at the pole are \(O(h_i)\), the
surface exponential has quadratic correction \(O(h_i r^2)\).
Thus the squared distance from the pole is the tangent metric
quadratic form up to \(O(h_i r^3+r^4)\). The logarithmic correction
on the rim has an even term \(O(h_i^2)\) and a remainder
\(O(h_iR_i+R_i^2)\). Only the latter contributes to the first
mode. Multiplying a constant height of size \(O(a_{i-1})\) by the
vertical factor contributes at most \(Ca_{i-1}(h_iR_i+R_i^2)\)
to that mode. The frame tilt subtracts \(k_i\) from the slope
up to \(O(h_i^2)\). These statements hold also after applying
\(r\partial_r\).

In either trace the regular Green remainder is bounded by
\(C(a_iR_i^{\frac32}+a_{i-1}R_i^2)\), from the expansion at the current
pole and the smooth expansion at the separated pole. At the first
upper rim the change of pole adds \(O(\delta|k_1|+\delta^2)\)
to the regular value and to the slope. The leading dipole gives
\(\frac{d_i^\pm}{R_i}\) and \(-\frac{d_i^\pm}{R_i}\) in the two
traces. Its bounded remainder contributes \(O(|d_i^\pm|)\), and
distance and normal conversion add at most
\(C(h_i^2+h_iR_i+R_i^2)\frac{|d_i^\pm|}{R_i}\) in norm. These
bounds use \(h_i=O(a_{i-1})=O(a_i(1+|\log a_i|))\). In particular
the regular Green remainder divided by \(a_iR_i\) is
\(O(\sqrt{R_i}+(1+|\log a_i|)R_i)\).

\subsection{The punctured Dirichlet problems}

On a punctured reference surface let \(r\) be the distance to the
nearest pole, truncated above by a fixed small constant. The
\(\mathcal X\) norm is the supremum of rescaled \(C^{2,\alpha}\)
norms on charts of radius comparable to \(r\). The \(\mathcal Y\)
norm is the corresponding supremum of rescaled \(C^{0,\alpha}\)
norms multiplied by the chart radius squared. The boundary charts
have uniform scaled norms because the rims are circular in the cut
coordinates and the poles stay separated.

\begin{lemma}\label{lem:local-sheet}
On a sheet as above, fix an upper bound for traces in units of
\(R_j^2\). For sufficiently small \(\delta\) the following estimates
hold with constants independent of \(N\).
\begin{enumerate}
\item The zero-Dirichlet Jacobi operator is invertible and
\begin{equation}\label{eq:sheetinv}
 \|P_D^{-1}F\|_{\mathcal X}\le CL^2\|F\|_{\mathcal Y}.
\end{equation}
\item A vertical trace \(\varphi_j\) on rim \(j\), supported in the
modes \(|m|\ge2\), has a \(P\)-harmonic extension with zero trace
on the other rims and \(\mathcal X\) norm at most \(C\|\varphi_j\|_{C^{2,\alpha}}\).
At rim \(i\) its vertical \(R_i\partial_r\) derivative differs from
\(-|D_\theta|\varphi_j\) for \(i=j\), and from zero otherwise, by
at most \(CR_jL^2\|\varphi_j\|_{C^{2,\alpha}}\) in \(C^{1,\alpha}\).
Here \(|D_\theta|\) has symbol \(|m|\).
\item Let \(u\) be the logarithmic and dipole graph plus these
extensions, with \(\|\varphi_j\|_{C^{2,\alpha}}\le CR_j^2\). There is a
minimal graph \(u+w\) with the same vertical traces, unique in
the contraction ball for \(w\), and
\begin{equation}\label{eq:sheeterror}
 \|w\|_{\mathcal X}\le C(a_*^2L^6+a_*^{3-2\beta}L^8).
\end{equation}
For two such linear graphs on the same punctured sheet, with the
same fiber parametrization, the corrections satisfy
\begin{equation}\label{eq:sheet-lip}
 \|w-\bar w\|_{\mathcal X}
 \le C(a_*L^4+a_*^{2-2\beta}L^6)\|u-\bar u\|_{\mathcal X}.
\end{equation}
\end{enumerate}
\end{lemma}

\begin{proof}
On \(S\) the maximum principle bounds the positive Dirichlet Green
kernel by the closed one. On \(U_+\) the min--max principle keeps
the second Dirichlet eigenvalue uniformly positive. If \(\varphi\)
is the normalized first closed eigenfunction with eigenvalue
\(\lambda_1<0\), use a cutoff \(\zeta\) affine in \(\log r\)
between \(2R_1\) and a fixed radius, zero inside and one outside.
Then
\[
 \int (\zeta\varphi)P(\zeta\varphi)
 =\lambda_1\int \zeta^2\varphi^2+\int |d\zeta|^2\varphi^2.
\]
The first term tends uniformly to \(\lambda_1\), bounded away
from zero, while the second is \(O(|\log R_1|^{-1})\) by the
uniform eigenfunction bound. Hence \(P_D^{-1}\) is bounded on
\(L^2\). Set \(\mathcal K=(P_D+C_0)^{-1}\), with \(C_0\) large
enough to make the shifted zeroth-order coefficient positive.
The identity
\[
 P_D^{-1}=\mathcal K+C_0\mathcal K^2+C_0^2\mathcal K P_D^{-1}\mathcal K
\]
bounds the Dirichlet kernel by \(C(1+|\log d(x,y)|)\) in absolute
value. Indeed, the first kernel is dominated by the positive
closed shifted kernel, and the latter terms are bounded using
\(\|\mathcal K(x,\cdot)\|_{L^2}\le C\) and the resolvent bound.
On an annulus of radius \(s\) the integral of this logarithmic
kernel is at most \(Cs^2(1+|\log s|)\), uniformly in \(x\). To see this, integrate
the intersection area with balls about \(x\), bounded by the
smaller of \(Cs^2\) and the ball area. Multiplication by \(s^{-2}\)
and summation over dyadic annuli costs \(CL^2\). Interior and
boundary scaled Schauder estimates now give \eqref{eq:sheetinv}
\cite[Sections 6.1 and 6.2]{GT}.

To define the graph fibers, let \(Z(q,t)\) have the cylinder
coordinates of \(q\) with its height increased by \(\frac{t}{\omega(q)}\).
In each rim annulus choose a radial cutoff \(\chi\) equal to one
for \(R_i\le r\le (1+c)R_i\), for a fixed \(c>0\), and zero for
\(r\ge 2R_i\). Set
\[
 \Phi(q,t)=\exp_q\!\left((1-\chi(q))t\nu(q)
                     +\chi(q)\exp_q^{-1} Z(q,t)\right).
\]
This is exactly vertical near the rim and is the normal
exponential outside the annuli. The initial velocity has normal
component one and tangential component \(O(h_i+R_i)=O(R_i)\) on
the annulus by \eqref{eq:regime}. The scaled cutoff derivatives are
bounded.

For this construction extend the exact model profile of each
reference band to a collar of fixed width. Add the metric perturbation
multiplied by a height cutoff equal to one within \(0.33\delta\) of
the model slice and zero outside its \(0.35\delta\) band. Derivatives
of order \(j\) of the cutoff cost \(C_j\delta^{-j}\). Requiring
the perturbation to be at most \(\delta^{k+1}\) in the finite
\(C^k\) norm used below gives a uniformly controlled, positive
definite extension. Shrink the same metric neighborhood so that
the reference spheres differ from model slices by \(O(\delta^2)\)
in the required derivatives. The waist chart coefficients remain
uniformly bounded by their construction. Choose the reflected
extension by reflection. We check below that the graph stays in
the region where the extended and original metrics agree.

For (2) take the exterior harmonic extension of \(\varphi_j\)
in the cylinder coordinates, with factors
\(\bigl(\frac{R_j}{r}\bigr)^{|m|}\). Multiply it by \(\omega\) and
by a fixed cutoff supported away from the other pole. In a
scaled chart of radius \(r\), its \(P\)-source, multiplied by
\(r^2\), has norm at most
\[
 C(h_j^2+r)\left(\frac{R_j}{r}\right)^2
   \|\varphi_j\|_{C^{2,\alpha}}.
\]
Indeed the principal coefficients differ from the Euclidean
ones by \(O(h_j^2+r)\) and the differentiated height factor
and lower-order terms cost \(O(r)\). The decay follows from
\(|m|\ge2\) and harmonic estimates on annuli. On the fixed
cutoff region the bound is \(CR_j^2\|\varphi_j\|_{C^{2,\alpha}}\).
Thus the full \(\mathcal Y\) norm is at most
\(CR_j\|\varphi_j\|_{C^{2,\alpha}}\). Remove this source by
\eqref{eq:sheetinv} at cost \(CR_jL^2\|\varphi_j\|_{C^{2,\alpha}}\)
in \(\mathcal X\), with zero trace. This cost is smaller than the extension bound
by \eqref{eq:adjacent-radii}. Dividing by \(\omega\) in the
vertical collar, the original extension gives radial derivative
\(-|D_\theta|\varphi_j\) at its own rim and zero at the other.
The correction gives the asserted error on both rims.

For (3) use an affine orthonormal frame tangent to the sheet
at the chart center and rescale lengths by \(r\). The rescaled
metric is \(I+O(r)\) in \(C^{4,\alpha}\), and the scaled
reference graph differs from its tangent plane by \(O(r)\)
in the same norm. These follow from Taylor expansion and the
uniform derivative bounds of the metric extension and the
reference sheets. Write \(t=r\widehat t\) and let \(\Phi_r\)
be the scaled fiber map. On a fixed small interval in \(\widehat t\)
we have
\begin{equation}\label{eq:scaled-sheet-fiber}
 \|\Phi_r(x,\widehat t)-(x,\widehat t)\|_{C^{4,\alpha}}\le Cr.
\end{equation}
Indeed the scaled Christoffel symbols have \(C^{4,\alpha}\) norm
\(O(r)\) using two extra unscaled derivatives. Integrating the
geodesic equation and differentiating it through order five shows
that the scaled exponential differs from addition by \(O(r)\) in
these norms. Differentiating the inverse identity gives the same
estimate for the difference of the inverse exponential from
subtraction. The scaled unit normal is \(e_3+O(r)\). On the rim
annulus \(r\asymp R_i\), the scaled vertical vector divided by
\(\omega\) has the same bound because its tangential component
is \(O(h_i+R_i)\). Both terms in the interpolation are thus
\(\widehat t e_3+O(r)\) in the mixed coefficient norms. The scaled
cutoff preserves these bounds.

For \(\widehat u=\frac{u}{r}\), the immersion is
\(X(x)=\Phi_r(x,\widehat u(x))\). Its scalar mean curvature,
with the fixed choice of sign, is
\begin{equation}\label{eq:graph-mean-curvature}
 g_X^{jk}\big\langle \partial_{jk}X+
   \Gamma(X)(\partial_jX,\partial_kX),\nu_X\big\rangle ,
\end{equation}
where \(g_X\) is the induced metric and
\[
 \partial_{jk}X=\Phi_{r,jk}
 +\Phi_{r,j\widehat t}\partial_k\widehat u
 +\Phi_{r,k\widehat t}\partial_j\widehat u
 +\Phi_{r,\widehat t\widehat t}\partial_j\widehat u\,\partial_k\widehat u
 +\Phi_{r,\widehat t}\partial_{jk}\widehat u.
\]
For
\(\|\widehat u\|_{C^{2,\alpha}}\) small the induced metric is
uniformly invertible. It follows from \eqref{eq:scaled-sheet-fiber}
and the \(C^{0,\alpha}\) product estimate that the curvature
operator differs from the flat-graph operator by \(O(r)\) in the
\(C^2\) norm of maps from this ball in \(C^{2,\alpha}\) to
\(C^{0,\alpha}\). Two map derivatives require at most four mixed
derivatives of the fiber map, because the displayed formula
involves at most its second derivatives.

The unscaled operator vanishes at zero and its linearization is
\(P\), since the normal part of the initial fiber velocity is one.
The flat-graph remainder is cubic with quadratic first
derivative, by expansion of
\(\operatorname{div}(\frac{D\widehat u}{\sqrt{1+|D\widehat u|^2}})\).
The difference of the two operators contributes a quadratic
remainder of size \(Cr\|\widehat u\|_{C^{2,\alpha}}^2\) with
derivative bounded by \(Cr\|\widehat u\|_{C^{2,\alpha}}\).
Multiply these bounds by \(r\) to pass from scaled curvature
to \(r^2\) times unscaled curvature. For
\(\|u\|_{\mathcal X},\|v\|_{\mathcal X}\le M\) and
\(\frac{M}{r_*}\) small, the equation \(Pu+Q(u)=0\) therefore satisfies
\begin{align}
 \|Q(u)\|_{\mathcal Y}
 &\le C\left(M^2+\frac{M^3}{r_*^2}\right),\label{eq:qbound}\\
 \|Q(u)-Q(v)\|_{\mathcal Y}
 &\le C\left(M+\frac{M^2}{r_*^2}\right)\|u-v\|_{\mathcal X}.
 \label{eq:qlip}
\end{align}

In unscaled normal coordinates of the reference sheet,
write \(\Phi(q,t)=(y,z)\). Taylor expansion in \(t\) on the
rim annulus gives
\begin{equation}\label{eq:sheet-reprojection}
 |y-q|\le C(R_i|t|+t^2),\qquad |z-t|\le Ct^2.
\end{equation}
Here the linear term is the initial fiber velocity, and its
second \(t\)-derivative is uniformly bounded by the exponential
formula, since the cutoff is independent of \(t\). Off the
rim annuli the normal height is exactly \(t\).

Each of the at most two logarithmic terms on a sheet has
\(\mathcal X\) norm at most \(Ca_*L^2\) by \eqref{eq:adjacent-radii}.
The dipoles are smaller, and the trace extensions contribute
at most \(Ca_*^{2\beta}L^{2\beta}\). Taking \(M\) twice the resulting
bound for \(\|u\|_{\mathcal X}\) gives
\(\frac{M}{r_*}\le Ca_*^{1-\beta}L^2=o(1)\). By \eqref{eq:sheetinv}
and \eqref{eq:qlip}, the map \(w\mapsto-P_D^{-1}Q(u+w)\) on
zero-trace graphs has Lipschitz constant at most
\(C(a_*L^4+a_*^{2-2\beta}L^6)=o(1)\). Its value at zero is
bounded by the right-hand side of \eqref{eq:sheeterror},
which is \(o(a_*L^2)\). The contraction on the ball of twice this
bound proves \eqref{eq:sheeterror} \cite[Section~5.1]{GT}.
Subtracting the two fixed point equations and absorbing the
contraction term proves \eqref{eq:sheet-lip}. Since \(\beta<\frac{2}{3}\),
the bound in \eqref{eq:sheeterror} is also \(o(a_*r_*)\).

Finally, at the first rims the potentially largest logarithmic
displacement is at most
\(\frac{\beta}{2}(1+\eta_0)(1+\varepsilon)\delta+O(a_1)<0.32\delta\)
by \eqref{eq:scales} and the parameter bounds. For \(N=1\)
this applies to both central rims since the other pole stays
separated. The remaining sheets have height
\(O(a_2(1+|\log a_2|))=O(a_1)\) if \(N\ge2\).
The regular terms, dipoles and graph corrections change the
first-rim bound by \(o(\delta)\). The model height of the reference
sphere differs from the slice height by \(O(\delta^2)\), and the
normal velocity has model height derivative \(1+O(\delta^2)\).
The interpolated velocity changes this by \(O(R_i)\), with a
quadratic error in the displacement by Taylor expansion.
The full graph thus stays within \(0.32\delta+o(\delta)<0.33\delta\)
of the model slice, where the extension agrees with the original
metric.
\end{proof}

\subsection{The minimal necks}

In the waist chart the Euclidean catenoid is
\[
 (\rho\cos\theta,\rho\sin\theta,a_i s),\qquad
 \rho=a_i\cosh s,\qquad |s|\le T_i=\arcosh\frac{R_i}{a_i}.
\]
We add \(v\) times a transverse field with unit normal component.
The field is the unit normal near the waist and
\(\frac{\partial_z}{\tanh s}\) for \(|s|\ge2\), with a smooth
interpolation. Thus the ends stay on the cylinder. The metric
\(\rho^2(ds^2+d\theta^2)\) and the identity
\(\rho^2|\mathrm{II}|^2=2\sech^2s\) give the flat Jacobi operator
\(\partial_s^2+\partial_\theta^2+2\sech^2s\) after multiplication
by \(-\rho^2\).

\begin{lemma}\label{lem:local-neck}
Set \(W=\sqrt{R_i}\rho^{\frac32}\), and define \(C^{k,\alpha}_W\)
by taking the supremum of local \(C^{k,\alpha}\) norms on unit
\((s,\theta)\)-charts divided by \(W\) at the chart center.
Prescribe the \(|m|\ge2\) modes \(u^\pm\) of the vertical
displacement \(\frac{v(\pm T_i,\cdot)}{\tanh(\pm T_i)}\), with
\(\|u^\pm\|_{C^{2,\alpha}}\le C R_i^2\), and set the value and
\(s\)-derivative of the \(0,\pm1\) modes of \(v\) to zero at the
waist. There is a minimal neck with these data, unique in a
fixed ball in \(C^{2,\alpha}_W\). For two sets of data and the
corresponding flat Jacobi solutions,
\begin{equation}\label{eq:neck-lip}
 \big\|(v-\bar v)-(v_{\mathrm{lin}}-\bar v_{\mathrm{lin}})\big\|_{C^{2,\alpha}_W}
 \le C R_i\,\frac{\max_\pm\|u^\pm-\bar u^\pm\|_{C^{2,\alpha}}}{R_i^2}.
\end{equation}
The constant modes of the vertical height and its scaled radial
derivative at the rims are
\[
 \pm a_iT_i+O(R_i^3),\qquad
 \pm a_i+O\left(\frac{a_i^3}{R_i^2}+R_i^3\right).
\]
Their first harmonics are \(O(R_i^3)\). The constants are independent
of \(T_i\), the number of necks, and the position of the neck.
\end{lemma}

\begin{proof}
For \(|m|\ge2\) we solve the Dirichlet problem for the flat
operator in mode \(m\), with end values \(\tanh(\pm T_i)u^\pm_m\).
Since
\[
 \frac{W''}{W}=\frac94-\frac34\sech^2s,\qquad
 (-\partial_s^2+m^2-2\sech^2s)W
 \ge \left(m^2-\frac72\right)W,
\]
comparison bounds the weighted supremum of the solution coefficient
by the larger weighted end value plus
\(\frac{\|W^{-1}F_m\|_{C^0}}{m^2-\frac72}\), where \(F_m\)
is the coefficient of the source. These bounds sum in \(m\)
because the data are \(C^{2,\alpha}\) and \(\sum_{m\ge2}m^{-2}<\infty\).
Interior and boundary Schauder estimates on unit charts, where
\(W\) varies by a bounded factor, then give the weighted
\(C^{2,\alpha}\) bound \cite[Sections~6.1 and~6.2]{GT}.

For \(m=0\) we use the fundamental pair
\(1-s\tanh s,\tanh s\), and for \(|m|=1\) we use
\(\sech s,\sinh s+s\sech s\). Their Wronskians are \(1\) and \(2\).
On \(0\le t\le s\), the corresponding initial-value kernels
and their \(s\)-derivatives are bounded by \(C(1+s-t)\)
and \(C\frac{\rho(s)}{\rho(t)}\), respectively. Indeed, in the
constant mode the kernel equals
\(\tanh s-\tanh t+(s-t)\tanh s\tanh t\). In the first mode each
product is bounded by \(C\frac{\cosh s}{\cosh t}\), also after
one \(s\)-derivative. Since
\(\frac{\rho(t)}{\rho(s)}\le2e^{t-s}\), integrating a source
bounded by \(C\rho^\vartheta\), \(\vartheta>1\), bounds the output
and its first derivative by \(C\rho^\vartheta\).
We use the same argument in \(-s\) on the other half, and the
ODE gives local \(C^{2,\alpha}\) control. Taking \(\vartheta=\frac32\)
gives the flat inverse from \(C^{0,\alpha}_W\) to
\(C^{2,\alpha}_W\) with zero projected data. The flat lift
of any prescribed trace has bounded weighted norm by
\(W(\pm T_i)=R_i^2\).

Use \eqref{eq:graph-mean-curvature} in a patch rescaled by its
central value of \(\rho\). The metric differs from the Euclidean
one by \(O(\rho^2)\) through first derivatives by
\eqref{eq:metricjets}, and the graph has scaled size \(O(\frac{W}{\rho})\).
The catenoid and its graph field have bounded derivatives
in these charts. After subtracting the flat linearization and
multiplying by \(\rho\) to return to the equation scaled by
\(\rho^2\), the source is bounded by
\[
 C\left(\rho^3+\rho^2W+\frac{W^2}{\rho}\right).
\]
The terms are the ambient error at the catenoid, its linear
change in the graph, and the flat quadratic remainder.
For differences of graphs the metric coefficients in
\eqref{eq:graph-mean-curvature} require scaled
\(C^{1,\alpha}\) bounds, and the connection evaluated at two
graph heights requires scaled \(C^{2,\alpha}\) bounds by integration
between the heights. On the first neck, interpolate the uniform
bound for the second metric derivatives with the \(O(\delta^{-1})\)
bound for the third derivatives from Section~\ref{sec:preliminaries}.
This bounds the scaled coefficient error by
\[
 C\rho^2\left(1+\left(\frac{\rho}{\delta}\right)^\alpha\right)
 \le C R_1,
 \qquad R_1\left(\frac{R_1}{\delta}\right)^\alpha
 \le C a_1^{\beta-(1-\beta)\alpha}.
\]
Here the exponent is positive. All later neck graphs lie at
height \(O(a_{i-1}+R_i^2)=o(\delta)\), in the central band, where
the corresponding coefficient bound is \(C\rho^2\) by the smooth
band extension. The flat quadratic terms have Lipschitz
bound \(C\frac{W}{\rho}\le CR_i\) on the weighted ball after
division by the source weight. Thus the full remainder has
weighted Lipschitz constant \(CR_i\), and at zero its weighted
size is at most \(C R_i\) because \(\frac{\rho^3}{W}\le R_i\).

Apply the flat inverse to this remainder and add the flat lift
of the prescribed traces. The resulting map is a contraction
on a fixed weighted ball for small \(R_i\), and the inverse
preserves the zero projected data of the correction. Subtracting
the two fixed point equations bounds the difference of the
corrections by \(CR_i\|v-\bar v\|_{C^{2,\alpha}_W}\), while
the difference of the flat lifts is bounded by
\(C R_i^{-2}\max_\pm\|u^\pm-\bar u^\pm\|_{C^{2,\alpha}}\).
Absorption gives \eqref{eq:neck-lip}.

The three source terms have powers \(3,\frac72,2\) of \(\rho\)
and size \(O(R_i^3)\) at the ends. The initial-value bounds
therefore give \(v,\partial_s v=O(R_i^3)\) in the lower modes at
both ends. Conversion to vertical displacement and radial
derivatives uses the bounded factors \((\tanh s)^{-1}\) at the
rims. The flat derivative is \(\pm\frac{a_i}{\tanh T_i}\), which
differs from \(\pm a_i\) by \(O(\frac{a_i^3}{R_i^2})\).
Finally, on each fixed interval about the waist
\(\frac{W}{a_i}=O(\sqrt{R_i a_i})\), so the rescaled graph converges
in \(C^2\) to the catenoid. On the entire neck \(W\le R_i^2=o(a_i)\).
\end{proof}

\subsection{Matching the higher modes}

For higher-mode functions \(\psi=(\psi_i^\pm)\) on the positive
rims, put
\[
 \|\psi\|_*=\sup_{i,\pm}R_i^{-2}\|\psi_i^\pm\|_{C^{2,\alpha}}.
\]
The reflected rim data on the central sheet are determined by
reflection. Let \(\Pi\) denote the parameters of
Section~\ref{sec:global}.

\begin{lemma}\label{lem:higher-modes}
There are constants \(C_*\) and \(a_\sharp>0\), fixed before
choosing \(\delta\) and independent of \(N\) and \(g\in\mathcal U\),
with the following properties for
all \(\Pi\) in the parameter boxes with \(a_i\le a_\sharp\).
\begin{enumerate}
\item There is a unique \(\psi\) with \(\|\psi\|_*\le C_*\)
such that the higher modes of \(R_i\partial_r\) agree on each rim
after prescribing the higher modes of the linear sheet height
plus \(\psi_i^\pm\) as the common vertical trace and solving
the problems in Lemmas~\ref{lem:local-sheet} and~\ref{lem:local-neck}.
\item Each common higher-mode trace is \(O(R_i^2)\) in
\(C^{2,\alpha}\).
\item The central sheet has odd signed height under \(A\).
\item For fixed \(N,g\), the correction \(\psi\), the graphs, and
the lower-mode Cauchy data are continuous in \(\Pi\) on the fixed
reference domains described below.
\end{enumerate}
\end{lemma}

\begin{proof}
We use increasing cylinder radius for both derivatives being
matched. The sheet retains the lower modes of its linear trace.
The neck obtains its lower modes from the waist conditions.

For the flat neck in mode \(m\ge2\) the homogeneous basis is
\(e^{\pm ms}(m\mp\tanh s)\). Put \(\tau=\tanh T_i\) and
normalize each basis element to one at its own end. The
boundary-value matrix has diagonal entries one and off-diagonal
entries \(\omega_m=e^{-2mT_i}\frac{m+\tau}{m-\tau}\). The corresponding
outward derivative on the same end is \(m-\frac{1-\tau^2}{m-\tau}\).
At the opposite end its magnitude is \(O(m\omega_m)\).
Matrix inversion changes the diagonal derivative by
\(O(m\omega_m^2)\) and gives opposite-end transfer \(O(m\omega_m)\).
At \(s=\pm T_i\) we have \(v=\pm\tau u\), where \(u\) is
vertical displacement, and
\[
 R_i\partial_r\left(\frac{v}{\tanh s}\right)
 =\frac{\partial_s v}{\tau^2}
   -\frac{1-\tau^2}{(\tanh s)^3}v .
\]
The sign in \(v=\pm\tau u\) cancels the sign converting
\(\partial_s\) to the outward derivative. Thus both ends have
the principal multiplier \(\frac{m}{\tau}\), and the second term
adds a multiplier of size \(O(1-\tau^2)\).
The remaining errors are \(O(\frac{1-\tau^2}{m})\),
\(O(m\omega_m^2)\), and \(O(m\omega_m)\). They sum in
\(C^{1,\alpha}\) on \(C^{2,\alpha}\) inputs: the input coefficient
is \(O(m^{-2})\), the norm of a mode is \(O(m^{1+\alpha})\), and
\(\omega_m\le3e^{-2mT_i}\).
Since \(\tau^{-1}-1=O(1-\tau^2)\) and
\(1-\tau^2=\frac{a_i^2}{R_i^2}\), the flat derivative is
\(+|D_\theta|\) on its own end, with error
\(O(\frac{a_i^2}{R_i^2})\) including transfer. The nonlinear
correction adds Lipschitz error \(O(R_i)\) by
\eqref{eq:neck-lip} and \(W(T_i)=R_i^2\).

By Lemma~\ref{lem:local-sheet}(2), the linear sheet has principal
derivative \(-|D_\theta|\) at its own rim. Subtracting the sheet
derivative from the neck derivative gives the principal operator
\(2|D_\theta|\), invertible from
\(C^{1,\alpha}\) to \(C^{2,\alpha}\) on the higher modes by
the Neumann estimate on the disk \cite[Sections~6.2 and~6.7]{GT}.
Weight each output by \(R_i^{-2}\), as for the input.
For input rim \(j\) and output rim \(i\) on the same sheet,
Lemma~\ref{lem:local-sheet}(2), \eqref{eq:sheet-lip}, and
\eqref{eq:adjacent-radii} bound the weighted linear and
nonlinear errors by
\begin{align*}
 CL^2\frac{R_j^3}{R_i^2}
 &\le C a_*^\beta L^{2+3\beta},\\
 C\bigl(a_* L^4+a_*^{2-2\beta}L^6\bigr)\frac{R_j^2}{R_i^2}
 &\le C\bigl(a_* L^{4+2\beta}+a_*^{2-2\beta}L^{6+2\beta}\bigr).
\end{align*}
Neck errors keep the same bounds because both ends have the
same radius. Each row involves only its own rim, the other neck
rim, and at most one other sheet rim. Reflected traces have the
same norms. The supremum norm therefore bounds the full
Lipschitz error by a fixed multiple of the largest local bound,
which tends to zero by \eqref{eq:uniform-power-log}, independently of \(N\).

The higher modes of the linear sheet height and its radial
derivative are \(O(R_i^2)\) by the quadratic reference height
and the Green expansions. The leading logarithmic and dipole
terms belong to the lower modes. The scaled derivative of the
sheet correction is \(O(R_i^2)\) by \eqref{eq:sheeterror}, since
\(a_*^2 L^6+a_*^{3-2\beta}L^8=o(a_*^{2\beta})\) and
\(a_*^{2\beta}\le R_i^2\). The neck has the same bound at the
ends by \(W(T_i)=R_i^2\). Thus the
mismatch at \(\psi=0\) is bounded in the weighted output norm.
Subtract \(2|D_\theta|\psi\) from the mismatch and apply
\(-\bigl(2|D_\theta|\bigr)^{-1}\). Once the weighted ball contains
twice the norm of the value at zero, the uniform Lipschitz
estimate makes this map a contraction on it for small waists.
This proves (1) and (2). The central sheet graph problem
commutes with the action on signed heights by \(A\), and its
data are odd. Uniqueness gives (3).

For (4), keep \(N,g\) fixed. Near a given \(\Pi\), identify the
sheet domains using the varying cut-circle charts and cutoffs
in disjoint collars. On each neck use \(\frac{s}{T_i}\) to
fix the interval and its midpoint. The radii vary smoothly
by \eqref{eq:scales}, and the pulled-back norms are locally
equivalent. Work in the little H\"older spaces, the closures
of smooth functions in the indicated norms. The estimates
and smooth-data regularity show that the operators preserve
these spaces. Composition by varying smooth changes of
coordinates is continuous there by approximation. On the
fixed domains the linear inverses depend continuously on
the coefficients by the resolvent identity for the homogeneous
boundary problems. The boundary lifts and the nonlinear coefficients
are continuous as well. The fixed points lie in the interiors
of the balls. Hence at nearby parameters we can evaluate the
new contraction at the original fixed point, and the fixed-point
difference is bounded by twice the change of the contraction
there, measured in the new norm.
Applying this first to the local problems and then to the common
trace yields (4), since taking the low Fourier coefficients
of the two traces is continuous.
\end{proof}

\subsection{The lower-mode Cauchy data}

For a rim trace \(z\), write \(z_0\) for its constant coefficient
and \(z_1\) for its two first-harmonic coefficients in the horizontal
frame. Let \(\bar a_\delta\) be the largest first waist in
\eqref{eq:scales}. All waists are at most \(\bar a_\delta\), and
\(\bar a_\delta\asymp\frac{\delta}{|\log\delta|}\), as shown below.
By \eqref{eq:uniform-power-log}, the following bound tends to zero:
\begin{equation}\label{eq:seam-modulus}
 \mathcal E_\delta=
 \sup_{0<a\le\bar a_\delta}a^{\frac15}(1+|\log a|)^8 .
\end{equation}

\begin{lemma}\label{lem:rim-data}
After the matching of Lemma~\ref{lem:higher-modes}, the sheet
heights \(z^\pm\) at neck \(i\) satisfy
\begin{align}
 (z^\pm)_0
   &= H_i^\pm-c_i\pm b_i^\pm\log R_i+O(a_i\mathcal E_\delta),
      \notag\\
 (R_i\partial_r z^\pm)_0
   &=\pm b_i^\pm+O(a_i\mathcal E_\delta),\label{eq:scauchy0}\\
 (z^\pm)_1
   &=R_i(\ell_i^\pm-k_i)+\frac{d_i^\pm}{R_i}
     +O(a_iR_i\mathcal E_\delta),\notag\\
 (R_i\partial_r z^\pm)_1
   &=R_i(\ell_i^\pm-k_i)-\frac{d_i^\pm}{R_i}
     +O(a_iR_i\mathcal E_\delta).\label{eq:scauchy1}
\end{align}
On the neck the constant coefficients are \(\pm a_iT_i\) and
\(\pm a_i\), up to \(O(a_i\mathcal E_\delta)\). Both first
coefficients are \(O(a_iR_i\mathcal E_\delta)\).
\end{lemma}

\begin{proof}
We use the expansions of Section~\ref{sec:local} for the value
and \(R_i\partial_r\) traces. The quadratic reference height
contributes \(O(R_i^2)\) to the constant coefficient and has no
first harmonic. Its cubic remainder contributes \(O(R_i^3)\)
to the latter. Both errors are \(O(a_i^{2\beta-1})\) in their
respective units \(a_i\) and \(a_iR_i\).

The regular Green remainder is bounded by
\(C(a_iR_i^{\frac32}+a_{i-1}R_i^2)\). The distance logarithm and the
reciprocal normal factor differ from their leading terms by
\(O(h_i^2+h_iR_i+R_i^2)=O(R_i^2)\) because \(h_i=o(R_i)\).
Their contribution is thus bounded by \(Ca_{i-1}R_i^2\).
The reference chart errors of sizes \(O(h_i^2)\) and
\(O(h_i^2R_i)\) enter the constant and first coefficients,
respectively. The local dipole has remainder of size
\(C|d_i^\pm|\) and conversion error bounded by
\(C(h_i^2+h_iR_i+R_i^2)\frac{|d_i^\pm|}{R_i}\).
The dipole at a separate rim \(j\) contributes \(O(a_jR_j^2)\).
At the first upper rim we expand the singular term at the actual
axis intersection. Moving from the normal correspondence of
\(p_1\) changes the regular coefficients smoothly. Together with
the separation and slope errors, this adds \(O(\delta^2)\) to
the constant Taylor coefficient and \(O(\delta^2R_1)\) to the
first harmonics on the rim. The constant term has zero radial
derivative, and the linear term has the same first harmonics in
both traces.

After normalization, the latter bounds are controlled by
\[
 C\left(\sqrt{R_i}+R_i(1+|\log a_i|)
    +a_i(1+|\log a_i|)^2+\frac{a_jR_j^2}{a_iR_i}\right),
\]
with the last term absent if there is no second rim. Indeed,
\(h_i\le Ca_{i-1}\le Ca_i(1+|\log a_i|)\) and
\(|d_i^\pm|\le Ca_iR_i^2\). By \eqref{eq:adjacent-radii}, the
neighbor term is at most \(Ca_*^\beta L^{1+2\beta}\).
The first upper rim adds at most
\(\frac{C\delta^2}{a_1}\le Ca_1(1+|\log a_1|)^2\).

The higher-mode trace extensions have zero lower-mode value
at the rim. Their radial derivative errors are \(O(R_j^3L^2)\)
per input rim \(j\), by Lemma~\ref{lem:local-sheet}(2) and the
trace bound in Lemma~\ref{lem:higher-modes}. There are at most
two input rims. The nonlinear correction satisfies
\eqref{eq:sheeterror}. Even in the smaller units \(a_iR_i\),
\begin{align*}
 C\frac{R_j^3 L^2}{a_iR_i}
 &\le C a_*^{2\beta-1}L^{2+3\beta},\\
 C\frac{a_*^2L^6+a_*^{3-2\beta}L^8}{a_iR_i}
 &\le C\bigl(a_*^{1-\beta}L^6+a_*^{2-3\beta}L^8\bigr).
\end{align*}
Applying \(r\partial_r\) to the leading terms \(\log r\)
and \(\frac{1}{r}\) yields the signs in
\eqref{eq:scauchy0} and \eqref{eq:scauchy1}. The neck errors
in Lemma~\ref{lem:local-neck} are \(O(R_i^3+\frac{a_i^3}{R_i^2})\).
Their bound in units \(a_iR_i\) is
\(C(a_i^{2\beta-1}+a_i^{2-3\beta})\). Since
\(2\beta-1=2-3\beta=\frac15\) and every logarithmic power
above is at most \(8\), all the normalized errors are
\(O(\mathcal E_\delta)\).
\end{proof}

\section{The remaining equations and the proof of Theorem~\ref{thm:main}}
\label{sec:global}

\subsection{Finite-dimensional matching}

\begin{proposition}\label{prop:finite-matching}
There are parameter box radii and an upper bound for \(\delta\)
independent of \(N\) with the following property. For every
sufficiently small fixed \(\delta\), there is a metric neighborhood
\(\mathcal U\) independent of \(N\). For every \(g\in\mathcal U\)
and \(N\ge1\), the sheet and neck graphs can be chosen with equal
height and equal \(R_i\partial_r\) derivative on all common cylinders.
\end{proposition}

\begin{proof}
Fix \(g\) and write \(S=S_g\). By Lemma~\ref{lem:green-minimum},
choose \(\sigma>0\) so that the Hessian in \(x\) of \(G_g(p,x)\)
is at least \(\lambda_0>0\) on the ball of radius \(\sigma\) about
\(q_g(p)\), uniformly in \(p\) and \(g\). Let \(p_1\) vary on
\(S\), and take
\[
 p_i=\exp_{q_g(p_{i-1})}\xi_i,\qquad
 \xi_i\in T_{q_g(p_{i-1})}S,\quad |\xi_i|\le\sigma,
 \qquad 2\le i\le N.
\]
Since \(q_g(p)\) stays near \(Ap\), the poles on each sheet are
uniformly separated, including the central pair \(p_N,Ap_N\).

Fix \(0<\eta_0\le0.02\) and \(|t_i-1|\le\eta_0\). Define the
small waists recursively by
\begin{equation}\label{eq:scales}
\begin{aligned}
 2a_1\log\frac{2}{a_1}&=\delta t_1,\\
 2a_i\log\frac{2}{a_i}
    &=t_i a_{i-1}G_g(p_{i-1},p_i),\qquad 2\le i\le N .
\end{aligned}
\end{equation}
The separated Green values are bounded above and below by positive
constants. The function \(2a\log\frac{2}{a}\) is strictly
increasing for small \(a\), and the first equation gives
\(a_1\asymp\frac{\delta}{|\log\delta|}\) throughout the interval
for \(t_1\). If \(a_{i-1}\le\bar a_\delta\), evaluating this
function at \(\frac{a_{i-1}}{2}\) gives a value larger than
\(t_i a_{i-1}G_g(p_{i-1},p_i)\) for small \(\delta\).
Thus \(a_i\le\frac{a_{i-1}}{2}\). With \(L_i=\log\frac1{a_i}\),
the equations give
\begin{equation}\label{eq:degree-scale-ratio}
 a_i L_i\asymp a_{i-1},\qquad
 \frac{a_i}{a_{i-1}}\le\frac{C}{L_i},\qquad
 L_i-L_{i-1}=\log L_i+O(1)\quad (i\ge2),
\end{equation}
where the last relation follows by taking logarithms of the first.
This proves \eqref{eq:adjacent-radii} for consecutive rims.
The central pair has equal radii.

Take \(b_i^\pm=a_i(1+e_i^\pm)\), \(|e_i^\pm|\le\varepsilon
\le0.02\), and set
\begin{align*}
 c_1^*&=\frac{\delta}{2},&
 c_i^*&=\frac{a_{i-1}G_g(p_{i-1},p_i)}{2}\quad(i\ge2),\\
 k_1^*&=\frac{\ell_1^++\ell_1^-}{2},&
 k_i^*&=\frac{a_{i-1}\nabla_xG_g(p_{i-1},p_i)}{2}\quad(i\ge2).
\end{align*}
In \(k_1^*\) the upper gradient is evaluated at the normal
correspondence of \(p_1\), so both gradients are fixed before
choosing the tilt. The normalized coordinates
\[
 \frac{c_i-c_i^*}{a_{i-1}},\qquad
 \frac{k_1-k_1^*}{a_1},\qquad
 \frac{k_i-k_i^*}{a_{i-1}}\ (i\ge2),\qquad
 \frac{d_i^\pm}{a_iR_i^2}
\]
range over intervals or disks of radius \(\eta_0\). These choices
give the stated chart bounds. In particular the largest first-rim
logarithmic displacement is bounded by
\(\frac{\beta}{2}(1+\eta_0)(1+\varepsilon)\delta+o(\delta)
<0.32\delta\).

There are \(12N\) parameters, two for position, one for scale,
two for residues, one for midpoint, two for tilt, and four for
dipoles per neck. Let \(F_i^\pm\) and \(B_i^\pm\) be the
sheet-minus-neck differences of height and \(R_i\partial_r\)
derivative on the two rims. Both radial derivatives use increasing
radius. Lemma~\ref{lem:higher-modes} has matched all higher
modes, leaving three coefficients for each trace at each end,
hence \(12N\) equations. For each first harmonic we use the
horizontal frame obtained by rotating the normal at \(p_i\) into
the tilted axis and transporting the rotated frame to the waist.
At the upper end of the first neck we use the identification in
Section~\ref{sec:local}. Rotating the starting frame rotates the
cylinder and its Fourier coefficients together. The local
equations and their unique solutions commute with this rotation,
so the first-harmonic coefficients define tangent vectors
independent of the chosen frame.

From Lemma~\ref{lem:rim-data},
\begin{align}
 (F_i^\pm)_0
   &=H_i^\pm-c_i\pm b_i^\pm\log R_i\mp a_iT_i
                   +O(a_i\mathcal E_\delta),\notag\\
 (B_i^\pm)_0&=\pm(b_i^\pm-a_i)+O(a_i\mathcal E_\delta).
 \label{eq:constant-mismatch}
\end{align}
The residue equation is \(\frac{\pm(B_i^\pm)_0}{a_i}
=e_i^\pm+O(\mathcal E_\delta)\).
For \(i\ge2\), the separated pole on the upper sheet gives
\(H_i^+=b_{i-1}^-G_g(p_{i-1},p_i)+O(a_i)\), while
\(H_i^-=O(a_i)\), also at the central rim. For \(i=1\),
the leading heights are \(\delta\) and zero with errors
\(O(a_1+\delta^2)\). When the residues equal \(a_i\),
the logarithmic and neck terms cancel in the sum of heights.
In the difference they have combined value
\[
 2a_i\log R_i-2a_iT_i
 =-2a_i\log\frac2{a_i}+O\left(\frac{a_i^3}{R_i^2}\right)
 =-2t_i c_i^*+O\left(\frac{a_i^3}{R_i^2}\right).
\]
The residue changes contribute \(O(a_{i-1}\max|e_j^\pm|)\) in
either combination because \(a_i|\log R_i|=O(a_{i-1})\).
Since \(2c_i^*\asymp a_{i-1}\), division of the remaining
errors by \(a_{i-1}\) gives \(O(\eta_\delta)\), where
\(\eta_\delta=\mathcal E_\delta+\frac{1}{|\log\bar a_\delta|}\).
For the \(O(a_i)\) terms, we use \eqref{eq:degree-scale-ratio}
for \(i\ge2\) and the first waist equation for \(i=1\).
The first separation error has size \(\frac{\delta^2}{a_0}
=\delta=O(\mathcal E_\delta)\) after division. Thus the midpoint
and scale components are
\begin{align}
 -\frac{(F_i^+)_0+(F_i^-)_0}{2a_{i-1}}
  &=\frac{c_i-c_i^*}{a_{i-1}}+O(\max|e_j^\pm|+\eta_\delta),
 \label{eq:midpoint}\\
 -\frac{(F_i^+)_0-(F_i^-)_0}{2c_i^*}
  &=t_i-1+O(\max|e_j^\pm|+\eta_\delta).
 \label{eq:scale-mismatch}
\end{align}

The first harmonics satisfy
\begin{align}
 (F_i^\pm)_1&=R_i(\ell_i^\pm-k_i)+\frac{d_i^\pm}{R_i}
                           +O(a_iR_i\mathcal E_\delta),\notag\\
 (B_i^\pm)_1&=R_i(\ell_i^\pm-k_i)-\frac{d_i^\pm}{R_i}
                           +O(a_iR_i\mathcal E_\delta).
 \label{eq:first-mismatch}
\end{align}
Their difference divided by \(2a_iR_i\) is
\(\frac{d_i^\pm}{a_iR_i^2}+O(\mathcal E_\delta)\).
Write \(J_i^\pm=\frac{(F_i^\pm)_1+(B_i^\pm)_1}{2R_i}\).
For \(i\ge2\) the leading upper gradient is
\(b_{i-1}^-\nabla_xG_g(p_{i-1},p_i)\), and the other
regular gradients are \(O(a_i)\). Thus
\(-\frac{J_i^++J_i^-}{2a_{i-1}}\) is the normalized tilt
coordinate plus \(O(\varepsilon+\eta_\delta)\). At the first neck,
\(-\frac{J_1^++J_1^-}{2a_1}=\frac{k_1-k_1^*}{a_1}
+O(\mathcal E_\delta)\) by the choice of \(k_1^*\).
For the position component we have
\begin{equation}\label{eq:degree-relative-position}
 \frac{J_i^+-J_i^-}{a_{i-1}}
   =(1+e_{i-1}^-)\nabla_xG_g(p_{i-1},p_i)+O(\eta_\delta)
 \qquad(i\ge2).
\end{equation}
Pull the dual covector back by \(\xi_i\mapsto
\exp_{q_g(p_{i-1})}\xi_i\), then take its metric dual in the
position disk. At \(i=1\) use the vector
\(\frac{J_1^+-J_1^-}{a_1}\) on \(S\). These changes of equations
are invertible. The two constant derivatives and the sum and
difference of heights recover the original constant components.
The sum and difference of \(J_i^\pm\), together with the dipole
equations, recover the first harmonics.

Choose \(\varepsilon\) so that the \(C\varepsilon\) errors in the
midpoint, scale and tilt are at most \(\frac{\eta_0}{8}\). Then
choose \(\delta\) so that the total errors in these components and
the dipoles are at most \(\frac{\eta_0}{4}\), those in the residues
at most \(\frac{\varepsilon}{4}\), and those in the pulled-back
position components at most \(\frac{(1-\varepsilon)\lambda_0\sigma}{4}\).
All constants are independent of \(N\). Thus a scalar or disk
coordinate \(u\) of radius \(\varrho\), whenever
\(|u|^2\ge\frac{\varrho^2}{2}\), satisfies
\begin{equation}\label{eq:outward-block}
 \langle u,u+\mathrm{error}\rangle
 \ge |u|^2-\frac{\varrho}{4}|u|\ge\frac12|u|^2 .
\end{equation}
For a position component the derivative of
\(G_g(p_{i-1},\exp_{q_g(p_{i-1})}(t\xi_i))\) vanishes at zero
and its second derivative is at least \(\lambda_0|\xi_i|^2\).
Integrating to \(t=1\) and using \eqref{eq:degree-relative-position},
the pairing for \(|\xi_i|^2\ge\frac{\sigma^2}{2}\) is at least
\begin{equation}\label{eq:outward-position}
 (1-\varepsilon)\lambda_0|\xi_i|^2
 -(1-\varepsilon)\lambda_0\frac{\sigma}{4}|\xi_i|
 \ge \frac{(1-\varepsilon)\lambda_0}{2}|\xi_i|^2 .
\end{equation}
The first position has no boundary. In particular, when \(N=1\), the position parameter space is \(S\) alone.

For fixed \(N\), the normalized parameters form an iterated
bundle over \(S\), with position disks first, then scale and
residue intervals, then disks and intervals for the remaining
parameters. The centers and scales depend smoothly on preceding
coordinates. The reduced components are continuous by
Lemma~\ref{lem:higher-modes}(4). They define a tangent field
\(X\): lift each field to the next stage by a metric connection
(or the product connection for intervals) and add the next
component as a vertical vector. This construction preserves
previous components and makes each horizontal lift preserve the
fiber norm. Thus with \(q_j=\frac{|u_j|^2}{\varrho_j^2}\) and vertical
component \(X_j\), we have
\[
 Xq_j=\frac{2\langle u_j,X_j\rangle}{\varrho_j^2}
 \ge\gamma_0=\frac12\min\{1,(1-\varepsilon)\lambda_0\}
 \qquad\text{when }q_j\ge\frac12.
\]
The field vanishes precisely when all reduced components vanish.

To round the boxes, let \(\vartheta(t)=0\) for \(t\le\frac12\)
and \(\vartheta(t)=\exp(-\frac{1}{t-\frac12})\) otherwise.
In a slightly larger bundle take the sublevel
\(\sum_j\vartheta(q_j)\le\vartheta(1)\). It lies in the
boxes. On its boundary \(q_j\le1\), and for each active term
\(\vartheta'(q_j)\ge4\vartheta(q_j)\). Hence
\[
 X\!\left(\sum_j\vartheta(q_j)\right)
 \ge 4\gamma_0\vartheta(1)>0 .
\]
This proves regularity of the defining level and strict
outwardness with a bound independent of \(N\).
Contracting the normalized fibers to zero in reverse order
decreases the current \(q_j\), fixes earlier coordinates and
keeps later coordinates zero. The sublevel therefore retracts
to \(S\) and has Euler characteristic \(2\). A nowhere-zero
continuous \(X\) could be approximated on this compact domain
by a smooth nowhere-zero field still pointing outward.
For this approximation \(N\) and \(g\) are fixed.
Poincar\'e--Hopf \cite[\S6]{Milnor} excludes such a field.
At a zero, both lower-mode traces match. The higher-mode matching
and reflection give the asserted Cauchy data on all cylinders.
\end{proof}

\subsection{Smoothness, embeddedness, and index}

The pieces have equal height and radial derivative on each common
cylinder. Tangential differentiation gives equality of tangential and
mixed second derivatives. The minimal graph equation then gives the
same second radial derivative on both sides, since its coefficient
is positive. Thus the graphs join in \(C^{2,\alpha}\), and interior
regularity gives smoothness \cite[Section 6.4]{GT}. The two halves
are related by \(A\), and the odd height of the central sheet
follows from Lemma~\ref{lem:higher-modes}. Hence the surface is
\(A\)-invariant.

Use signed normal height over \(S\), positive towards \(U_+\).
The normal coordinates have uniform \(C^2\) bounds for heights
\(O(\delta)\). In product charts the coefficients of the geodesic
equation and their first derivatives are bounded, and their
\(O(\delta^{-1})\) second derivative bound is integrated over a
time of size \(O(\delta)\) in the second variational equation.
The initial normal field has bounded \(C^2\) norm. The tubular
coordinate maps and their inverses have uniformly bounded first
derivatives by the model and continuity for fixed \(\delta\).

For a sheet over the reference sphere \(B=S\) or \(U_+\), let
\(u\) be its full graph parameter and set \(M=Ca_*L^2\), with
\(a_*,L\) taken on that sheet. On the annulus of rim \(j\),
\(|u|+R_j|Du|\le M\) and \(\frac{M}{R_j}=o(1)\).
Write the actual normal coordinates as \((y(x),z(x))\), with
\(x\in B\). In \eqref{eq:sheet-reprojection}, the linear tangential
coefficient is \(O(R_j)\), its derivative is \(O(1)\), and the
tangential Taylor remainder has base derivative \(O(\frac{u^2}{R_j})\)
before composing with \(u(x)\). Thus \(Dy-I=O(M+\frac{M^2}{R_j})=o(1)\).
Off the annuli \(y=x\). Across each circle we extend the
displacement on a rescaled collar by taking
\(3d(-s,\theta)-2d(-2s,\theta)\) for \(s<0\), where \(d=y-x\)
and \(s\ge0\) is the outer collar parameter. This matches the
value and the first derivatives at zero. A fixed cutoff inside
the rescaled collar preserves the derivative bound \(o(1)\)
because \(d=o(R_j)\). The extended projection is a local
diffeomorphism of \(B\), hence a covering of the simply connected
sphere \(B\) and injective.

On a sheet over \(S\) the sum of the two logarithmic terms has
gradient bounded by \(\frac{CM}{R_j}\) on the segment joining \(x\) and
\(y(x)\) near rim \(j\). The segment stays at distance comparable
to \(R_j\) from its pole and a fixed distance from the other pole.
By \eqref{eq:sheet-reprojection} the change in this sum is bounded
by \(\frac{CM}{R_j}(R_jM+M^2)=O(M^2)\), and the change in height is
\(O(M^2)\) as well. Both are \(o(a_*)\).
The dipoles are bounded in height by \(C\sum_j a_jR_j\), the trace
extensions by \(C\sum_j R_j^2\), and the Dirichlet correction by
\eqref{eq:sheeterror}. These are all \(o(a_*)\) by
\eqref{eq:adjacent-radii} and \(\beta>\frac12\).
Consequently the height of the actual graph equals the sum of its
logarithmic terms at its projected point, up to \(o(a_*)\).
On the projected domain we also have
\(G_g(p_j,\cdot)\le\beta L_j+O(1)\), since the point remains
at distance at least \(cR_j\) from \(p_j\).

At the matching zero, \eqref{eq:constant-mismatch} gives
\(b_i^\pm=a_i(1+O(\mathcal E_\delta))\). Substituting these
residue bounds in \eqref{eq:scale-mismatch} and
\eqref{eq:midpoint} gives \(t_i=1+O(\eta_\delta)\) and
\(c_i=c_i^*+O(\eta_\delta a_{i-1})\).
For \(i<N\) the height of \(V_i\) with \(i\ge1\) is
\[
 b_i^-G_g(p_i,\cdot)-b_{i+1}^+G_g(p_{i+1},\cdot)+o(a_{i+1}).
\]
The height of \(V_N\) is
\(b_N^-(G_g(p_N,\cdot)-G_g(Ap_N,\cdot))+o(a_N)\).
For \(i\ge2\), \eqref{eq:scales} gives
\(b_{i-1}^-G_g(p_{i-1},p_i)=(2+o(1))a_iL_i\).
On a fixed small ball about \(p_i\) the incoming term is therefore
at least \((2-\epsilon_1-o(1))a_iL_i\), for any fixed
\(0<\epsilon_1<1-\beta\). Here we shrink the ball using the
off-diagonal gradient bound and \(a_{i-1}\asymp a_iL_i\).
In \(h_{V_{i-1}}-h_{V_i}\) the shared pole subtracts at most
\((2\beta+o(1))a_iL_i\), and the term from the other pole of
\(V_i\) is nonnegative, including for \(i=N\). Off this ball
the incoming term is bounded below by \(ca_{i-1}\) and the shared
term has size \(O(a_i)\). This proves separation on the full
overlap of the projected domains.

For \(1\le i<N\), the same incoming bound near \(p_{i+1}\)
dominates the single negative term of size at most
\((\beta+o(1))a_{i+1}L_{i+1}\). Away from this pole the first
term is at least \(ca_i\) and the second is \(O(a_{i+1})\).
Hence \(V_i\) has height at least \(ca_i\). Every \(V_i\)
for \(i\ge1\) has absolute height at most \(Ca_iL_i\).
By \eqref{eq:degree-scale-ratio}, a sheet at least two positions
farther inward than \(V_i\) has height \(O(a_{i+1})=o(a_i)\).
Reflection gives the corresponding comparisons on the other side.

For the exterior disk, a point of height \(z\) over \(U_+\)
has signed height \(\delta+z+O(\delta^2)\) over \(S\).
Indeed, \(U_+\) has height \(\delta+O_{C^3}(\delta^2)\) and
the derivative of signed height along its normal is
\(1+O(\delta^2)\), so the formula follows by Taylor expansion
for \(|z|=O(\delta)\). Since \(2a_1L_1=(1+o(1))\delta\),
the first displacement bound gives
\[
 \inf h_{V_0}\ge (1-\frac{\beta}{2}-o(1))\delta,\qquad
 \sup h_{V_1}\le (\frac{\beta}{2}+o(1))\delta .
\]
The second inequality uses the nonpositive second Green term,
including when \(N=1\) and this term comes from \(Ap_1\).
All sheets farther inward have absolute height \(O(a_1)=o(\delta)\).
The reflected bounds separate \(A(V_0)\) as well.

In the waist chart, the signed height over \(S\) differs from
\(c_i+z\) by \(O(R_i^2+h_iR_i+h_i^2)=O(R_i^2)\), by Taylor
expansion at the axis and \(h_i=O(a_iL_i)=o(R_i)\). The graph
preserves the polar angle, its radius stays positive because
\(W=o(\rho)\), and its vertical derivative is \(a_i+O(W)>0\)
because \(W\le R_i^2=o(a_i)\). Thus the neck is embedded.
The radius equals \(\rho\) for \(|s|\ge2\) and is \(O(a_i)\)
for \(|s|\le2\), so the neck meets its cut cylinder only at the rims.

Using \(2a_i\log\frac{2}{a_i}=2t_ic_i^*\) and the midpoint
estimate gives \(c_i=(1+o(1))a_iL_i\).
Also \(a_iT_i=(1-\beta)a_iL_i+O(a_i)\).
The neck therefore lies in the height interval
\[
 \big[(\beta+o(1))a_iL_i,\ (2-\beta+o(1))a_iL_i\big] .
\]
For the first neck these endpoints are
\((\frac{\beta}{2}+o(1))\delta\) and
\((1-\frac{\beta}{2}+o(1))\delta\).
The scale relation \eqref{eq:degree-scale-ratio} separates
all these intervals and their reflections. A sheet farther inward
than \(V_i\) has height of size at most \(Ca_i=o(a_iL_i)\).
A sheet \(V_j\) with \(1\le j\le i-2\) lies above the interval
since its height is at least \(ca_{i-2}\). For \(i\ge2\), \(V_0\)
lies above it by the exterior bound. The negative sheets lie on
the other side of \(S\), and the central sheet is covered by the
inward comparison whenever it is nonincident.

An incident sheet stays outside its cut cylinder in the relative
collar because the fibers there are vertical. In the rest of the
rim annulus its original distance from the cylinder is at least
\(cR_i\) and it moves by \(o(R_i)\). Farther out in the waist chart,
\(r\ge2R_i\), the normal has horizontal component \(O(r+h_i)\),
so the horizontal shift is \(O((r+h_i)|u|+u^2)=o(r)\).
Here \(|u|=o(R_i)\) on either incident sheet by
\eqref{eq:adjacent-radii}. Outside a fixed neighborhood of the
pole the original distance stays bounded below. This argument
also applies at both rims of the central sheet for \(N=1\).
The pieces therefore meet only along their matching circles.
The two disks and the \(4N-1\) annuli form a connected closed
surface of Euler characteristic two, hence a two-sphere.

On the flat catenoid,
\(( -\partial_s^2-2\sech^2s)\sech s=-\sech s\).
The second variation on \(\chi\sech s\) is
\[
 2\pi\int\bigl((\chi')^2-\chi^2\bigr)\sech^2s\,ds<0
\]
for a fixed cutoff \(\chi\) equal to one on a sufficiently large
interval about zero and with bounded derivative supported outside
that interval. The positive term tends to zero as we move the
cutoff out, since \(\sech^2 s\) decays exponentially.
On this fixed support the metric and graph converge in \(C^2\)
after rescaling by \(a_i^{-1}\), by \eqref{eq:metricjets} and
\(a_i^{-1}W=O(\sqrt{a_i R_i})\).
The test remains negative on every neck, uniformly for small
\(\delta\). Disjoint supports give zero mixed terms, so these
\(2N\) tests span a negative definite subspace.

\subsection{The open set and the residual statement}\label{sec:open}

We fix the parameter radii and then choose \(\delta\) using the
uniform matching estimates, with \(a_i\le\bar a_\delta\) for all
\(i\). For this fixed \(\delta\), we shrink the open neighborhood
of Lemma~\ref{lem:stable-open} in a sufficiently high finite
\(C^k\) topology to preserve the spectral gaps, the Green minima
and the reference-band geometry. In the same neighborhood we
impose the \(\delta^{k+1}\) bound for the metric extension and the
\(\delta^2\) bound for the first separation, by continuity at the
model. These choices are independent of \(N\). The construction
thus gives both assertions of Theorem~\ref{thm:main} on a common
nonempty open set \(\mathcal U\).

\begin{lemma}\label{lem:white}
Let \(p\colon\widehat Y\to Y\) be a finite covering of closed
three-manifolds. A smooth metric \(g\) on \(Y\) is bumpy if and only
if \(p^*g\) is bumpy. The metrics with this property form a residual
subset of the space of smooth metrics on \(Y\) with the
\(C^\infty\) topology.
\end{lemma}

\begin{proof}
The map \(p\) is a local isometry. Composing a minimal immersion
into \(\widehat Y\) with \(p\) preserves its normal bundle and
Jacobi operator. Conversely, a connected minimal immersion
\(F\colon\Sigma\to Y\) lifts on each component of the finite
cover \(\{(x,y)\in\Sigma\times\widehat Y:F(x)=p(y)\}\) of
\(\Sigma\). A nonzero normal Jacobi field pulls back to a
nonzero field on each component. This proves the equivalence.

For the residual assertion we use White's finite-regularity theorem
\cite[Theorem~2.9]{White}. Choose one smooth closed connected
\(\Sigma\) of each diffeomorphism type in dimensions one and two.
Fix background norms on \(\Sigma\) and an embedding of \(Y\) in
Euclidean space. For each positive integer \(m\), take the
\(C^3\times C^2\) closure of the smooth pairs \((F,J)\), where
\(F\colon\Sigma\to Y\) and \(J(x)\in T_{F(x)}Y\), satisfying
\[
 \|F\|_{C^4}+\|J\|_{C^3}\le m,\qquad
 |dF(v)|\ge\frac{|v|}{m},\qquad \|J\|_{C^0}=1.
\]
Arzel\`a--Ascoli makes this closure compact, and the lower bounds
keep \(F\) immersed and \(J\) nonzero. The metrics admitting a
minimal \(F\) and a normal Jacobi field \(J\) in this compact set
form a closed set in every finite \(C^r\) topology, \(r\ge5\).
Indeed a convergent sequence of metrics has a subsequence of
witnessing pairs converging in \(C^3\times C^2\). The minimal
equation, normality and the Jacobi equation pass to the limit:
they involve at most two derivatives of the metric, three of
\(F\), and two of \(J\). In local graph coordinates, elliptic
regularity gives the regularity required by White's theorem
\cite[Chapter~6]{GT}\cite[Remark~2.7]{White}.
The complement of each closed set therefore contains all
\(C^r\) bumpy metrics and is dense in the \(C^r\) topology.

These complements are open and dense on smooth metrics. For
density, in any given \(C^\infty\) neighborhood of a smooth
metric choose a \(C^r\) ball, restricted to smooth metrics,
contained in the neighborhood, with \(r\ge5\). Choose a \(C^r\)
bumpy metric in that ball and approximate it in \(C^r\) by smooth
metrics. The ball and the complement under consideration are
\(C^r\) open, so a smooth approximant belongs to both. Every
smooth metric with a degenerate closed minimal immersion has a
smooth witness in some compact set above, after normalizing the
field and enlarging \(m\). Hence the countable intersection of
the smooth open dense complements consists precisely of the
smooth bumpy metrics.
\end{proof}

For \(p=\pi\), Lemma~\ref{lem:white} shows that the metrics in
\(\mathcal U\) with bumpy lift form the intersection of \(\mathcal U\)
with a residual set; since \(\mathcal U\) is open, this is a residual
subset of \(\mathcal U\). Each such metric
already has the constructed spheres for all \(N\). This completes
the proof of Theorem~\ref{thm:main}.

\subsection*{Acknowledgments}
This work was partially supported by the National Natural Science
Foundation of China (Grant Nos. 12471050 and 12201138) and NSF of Henan
Province (Grant No. 262300421869).

\subsection*{Declaration of AI use}
 ChatGPT (OpenAI) was used to develop and check mathematical arguments
and to assist with the preparation of this manuscript.

\end{document}